\documentclass[11pt]{article}
\usepackage[a4paper,margin=26mm]{geometry}
\usepackage[T1]{fontenc}
\usepackage{lmodern}
\usepackage{booktabs,array}
\usepackage{amsmath,amssymb,amsthm,mathtools,bm,microtype}
\usepackage[colorlinks=true,linkcolor=black,citecolor=black,urlcolor=black]{hyperref}
\numberwithin{equation}{section}
\newtheorem{theorem}{Theorem}[section]
\newtheorem{lemma}[theorem]{Lemma}
\newtheorem{proposition}[theorem]{Proposition}

\theoremstyle{remark}\newtheorem{remark}[theorem]{Remark}
\newcommand{\T}{\mathbb T}
\newcommand{\R}{\mathbb R}
\newcommand{\E}{\mathbb E}
\newcommand{\Prob}{\mathbb P}
\newcommand{\Ff}{\mathcal F}
\newcommand{\ind}{\mathbf 1}
\newcommand{\dd}{\,\mathrm d}
\newcommand{\norm}[2]{\left\|#1\right\|_{#2}}
\newcommand{\ii}{\mathrm i}
\allowdisplaybreaks[1]
\hypersetup{pdftitle={First-order randomized splitting for the cubic nonlinear Schrodinger equation in H1(T3)}}

\title{First-order randomized splitting for the cubic nonlinear
Schr\"odinger equation in \(H^1(\mathbb T^3)\)}

\author{
Bing Li\thanks{School of Mathematical Sciences,
Chengdu University of Technology, Chengdu 610059, China.
E-mail: \texttt{libing@cdut.edu.cn}}
\and
Yanni Wang\thanks{School of Mathematics,
Hunan University, Changsha 410082, China.
E-mail: \texttt{Wangyanni@hnu.edu.cn}}
\and
Yifei Wu\thanks{School of Mathematical Sciences,
Nanjing Normal University, Nanjing, China.
E-mail: \texttt{yerfmath@gmail.com}}
\and
Fangyan Yao\thanks{Department of Applied Mathematics,
The Hong Kong Polytechnic University, Hong Kong.
E-mail: \texttt{fangyan.yao@polyu.edu.hk}}
}

\date{}

\date{}
\begin{document}
\maketitle

\begin{abstract}
We prove first-order strong convergence of a projected randomized
splitting method for the defocusing cubic nonlinear Schr\"odinger
equation on \(\mathbb T^3\) with initial data in
\(H^1(\mathbb T^3)\). At each time step, we apply the nonlinear flow
between two linear substeps of lengths \(\zeta_n h\) and
\((1-\zeta_n)h\), where the \(\zeta_n\) are independent and
uniformly distributed on \([0,1]\).
For the numerical solution \(U^n\), we prove the error bound
\[
 \Bigl(
 \mathbb E\max_{0\le nh\le T}
 \|U^n-u(nh)\|_{L^2(\mathbb T^3)}^2
 \Bigr)^{1/2}
 \le C_{T}(h+N^{-1})
\]
under \(hN\le1\), where \(h\) is the time step, \(N\) is the
Fourier cutoff, and the constant is independent of \(h\) and \(N\).

Randomization addresses two difficulties that arise at \(H^1\)
regularity. Martingale cancellation yields a first-order bound on
the accumulated quadrature error using only half-order temporal
regularity of the cubic interaction. For nonlinear stability,
conditional averaging over the same random splitting time allows
us to apply periodic Strichartz estimates without requiring a
uniform \(L^\infty\) bound on the numerical solution. A stopping-time
argument then combines higher moment estimates with the uniform
mass bound to remove the smallness assumption on the error.
Numerical experiments demonstrate that the
proposed method achieves first-order convergence and outperforms
both Lie and Strang splitting in \(L^2\) accuracy.
\end{abstract}

\section{Introduction}\label{sec:introduction}

In this article, we study the numerical approximation of the
defocusing cubic nonlinear Schr\"odinger equation
\begin{equation}\label{eq:pde}
 \ii\partial_tu+\Delta u=|u|^2u,\qquad u(0)=u_0\in H^1(\T^3),
\end{equation}
on the three-dimensional torus \(\T^3=(\R/2\pi\mathbb Z)^3\).
The problem is globally
well posed in \(H^1(\T^3)\)~\cite{B93},
and conservation of mass and
energy \(\mathcal H(u)=\tfrac12\norm{\nabla u}{L^2}^2+
\tfrac14\norm{u}{L^4}^4\) yields a uniform \(H^1\) bound for the solution.

{\color{black}Splitting methods are particularly attractive for \eqref{eq:pde}
since both the linear and the nonlinear flows are explicit.
For Lie splitting, first-order convergence in \(L^2\) was proved
in~\cite{ESS16} for \(H^2\) initial data.
To reduce the loss of derivatives, Ostermann and Schratz~\cite{OS18}
introduced a low-regularity exponential integrator that achieves
first-order convergence in \(H^r(\T^d)\) for \(H^{r+1}(\T^d)\)
initial data with \(r>d/2\).
In one space dimension, Wu and Yao~\cite{WY22} further eliminated
the loss of derivatives for \(r>3/2\).
For the integrator of Ostermann and Schratz, Alama
Bronsard~\cite{AB23} established first-order convergence in
\(L^2\) for \(H^{7/4}(\T^3)\) initial data.
Further developments for the cubic NLS include a filtered
Fourier integrator~\cite{ORS21}, second-order schemes~\cite{KOS19,OWY22},
explicit symmetric integrators~\cite{FMW25}, and a method for
Neumann boundary conditions~\cite{BLW23}.
For a general framework and applications to other dispersive
equations, see~\cite{BW24a,BW24b,CLLY25,HS17,JZ26,LSZ23,LW26,LWZ23,LS23,OS19,RS21,SWZ21,WZ22a}.}

{\color{black}For \(H^1\) initial data, Ostermann, Rousset, and Schratz
used discrete Bourgain spaces to derive \(L^2\) error estimates
for a Fourier integrator~\cite{ORS23} and for filtered Lie
splitting~\cite{ORS22} on \(\T\).
Li and Wu~\cite{LW21} proved an \(L^2\) error bound of order
\(h\sqrt{\log(1/h)}+N^{-1}\) for a fully discrete Fourier
integrator without any CFL condition.
For splitting methods, Wu~\cite{Wu22} obtained order
\(4/5-\varepsilon\) with a modified scheme. More recently,
Cao et~al.~\cite{CLWY26} proved convergence of order
\(1-\varepsilon\) for a resonance-preserving frequency-splitting
method, where \(\varepsilon>0\) can be arbitrarily small.}
{\color{black}However, in three dimensions, first-order convergence in \(L^2\)
is more difficult to establish at the same regularity.
Ji and Ostermann~\cite{JO25} extended the analysis of filtered
Lie splitting to higher dimensions. For \(H^1(\T^3)\) initial
data, they obtained an \(L^2\) error bound of order \(h^{1/2}\).
The filter retains frequencies up to \(h^{-1/2}\) in each
coordinate. At this cutoff, the standard \(L^2\) projection error
estimate for \(H^1\) initial data is already of order \(h^{1/2}\).
To obtain a first-order error bound, we therefore need a Fourier
cutoff of at least order \(h^{-1}\).}

{\color{black}At this resolution, two difficulties arise for \(H^1\)
initial data. First, even if stability is established, summing
the norms of the local quadrature errors yields only a half-order
error bound, as explained in Section~\ref{sec:intro-randomization}.
Second, nonlinear stability is itself difficult to establish in
three dimensions, since \(H^1(\T^3)\) does not embed into
\(L^\infty(\T^3)\).}

\subsection{Main result}
\label{sec:main-result}

{\color{black}Our idea is to randomly choose when to apply the
nonlinear flow within each time step. This allows us to exploit
cancellation in the accumulation of local errors and to
establish nonlinear stability through averaging in time.}

{\color{black}We now introduce the proposed randomized splitting method.}
Let \(P_N\) be the Fourier projection onto the modes
\(|k|_\infty\le N\). We denote the linear and nonlinear flows by
\[
 S(t)=e^{\ii t\Delta},\qquad \mathcal N_h(z)=e^{-\ii h|z|^2}z.
\]
Let \(\zeta_n\) be independent random variables uniformly distributed
on \([0,1]\), and set \(t_n=nh\). Starting from \(U^0=P_Nu_0\), we define
\begin{equation}\label{eq:exactmethod}
 U^{n+1}=S((1-\zeta_n)h)P_N\mathcal N_h(S(\zeta_nh)U^n).
\end{equation}
Our main result is the following theorem.

\begin{theorem}[First-order strong convergence]\label{thm:global-unit-cutoff}
Let \(R_0\ge1\), \(T>0\), and let \(u_0\) be deterministic with
\(\norm{u_0}{H^1(\T^3)}\le R_0\). Suppose that \(N\ge1\) is an integer,
\(0<h\le1\), \(hN\le1\), and \(J\in\mathbb N_0\) satisfies \(Jh\le T\).
For the method \eqref{eq:exactmethod}, one has
\begin{equation}\label{eq:global-error}
 \left(\E\max_{0\le n\le J}
       \norm{U^n-u(t_n)}{L^2(\T^3)}^2\right)^{1/2}
 \le C_{R_0,T}(h+N^{-1}).
\end{equation}
Moreover,
\begin{align}
\big\|{U^{n+1}}\big\|_{L^2(\T^3)}
 &\le\norm{U^n}{L^2(\T^3)}\le\norm{u_0}{L^2(\T^3)},
      \quad 0\le n<J,\label{eq:rawmass}\\
 \E\max_{0\le n\le J}\norm{U^n}{H^1(\T^3)}^2
 &\le C_{R_0,T}.\label{eq:global-H1-moment}
\end{align}
The constant depends only on \(R_0,T\). The expectation is taken over
the random nodes \((\zeta_n)\).
\end{theorem}

For \(N=\lfloor h^{-1}\rfloor\), the method thus achieves first-order
convergence in the maximal root-mean-square \(L^2\) norm, which also holds for the
pseudospectral implementation in Remark~\ref{rem:IN}.

\begin{remark}[Related work]\label{rem:related-randomized-splitting}
{\color{black}Hofmanov\'a, Kn\"oller, and Schratz~\cite{HKS20} used
a stratified random approximation and martingale estimates to
analyze a randomized exponential integrator for the modulated
cubic NLS. Their method also applies to~\eqref{eq:pde}.}
While preparing this manuscript, we became aware of the work of Lin
and Zhou~\cite{LZ26}, in which a similar randomization of the splitting
time is studied. 
They average \(M\) independent steps and use the resulting propagator
in a Parareal method. Under an \(H^2(\mathbb T^d)\) bound on the exact
solution, \(d\le3\), their sequential scheme has a maximal
root-mean-square \(L^2(\mathbb T^d)\) error of order
\(h^2+M^{-1/2}h^{3/2}\). This gives order \(3/2\) for \(M=1\)
and order two for \(M\sim h^{-1}\). 
Their Parareal analysis assumes an exact fine propagator. 
The contribution of the present paper is
the convergence analysis at \(H^1(\mathbb T^3)\) regularity, including
stability estimates uniform in \(N\) under \(hN\le1\).
\end{remark}

\subsection[Main ideas of the proof]{\textcolor{black}{Main ideas of the proof}}
\label{sec:intro-randomization}

Let \(u_N\) denote the Fourier Galerkin approximation
of the exact solution. Since the spatial discretization
error is of order \(N^{-1}\), the main task is to
establish a first-order temporal error bound uniformly
in \(N\) under the condition \(hN\le1\).

The key idea is to exploit randomization in two ways.
We set \(F(z)=|z|^2z\) and write \(\E_n\) for conditional
expectation given the samples before step \(n\).

\emph{1. Cancellation of the randomized local error.}
Sampling at \(h\zeta_n\) gives an unbiased quadrature rule for
the cubic interaction along the free evolution of \(u_N(t_n)\).
Thus the quadrature defect \(R_{2,n}\) in~\eqref{eq:deriv-quadrature-defect}
satisfies \(\E_n R_{2,n}=0\). After removing the linear evolution,
the increments \(S(-t_{n+1})R_{2,n}\) form a martingale difference
sequence. By orthogonality and unitarity,
\[
 \E\Big\|\sum_{n=0}^{J-1}S(-t_{n+1})R_{2,n}\Big\|_{L^2(\T^3)}^2
 =\sum_{n=0}^{J-1}\E\norm{R_{2,n}}{L^2(\T^3)}^2
 \lesssim h^2.
\]
The variance bound rests on the half-order time regularity of the
frozen cubic \(s\mapsto S(-s)F(S(s)v)\). To sum the local estimates
as \(v=S(-t_n)u_N(t_n)\) changes from step to step, we control the
total variation of \(S(-t)u_N(t)\) in \(H^1\).

Summing the norms of the defects would cost a factor of
\(\sqrt{J}\) by Cauchy--Schwarz, giving only \(O(h^{1/2})\)
over a fixed time interval. In our proof, conditional centering
removes the quadrature defect from the linear error pairing,
while the variance bound controls its quadratic contribution
in the conditional moment recursion. Together with the nonlinear
stability estimates and the stopping-time argument below, these
bounds yield the first-order maximal root-mean-square error
estimate.

\emph{2. A probabilistic approach to nonlinear stability.}
The usual \(L^2\) Lipschitz estimate for the cubic nonlinearity
requires \(L^\infty\) bounds on both solutions. The energy estimate
cannot supply these bounds since \(H^1(\T^3)\) does not embed into
\(L^\infty(\T^3)\). We retain the factor of modulus one in the nonlinear flow
to avoid such a bound on the numerical solution. The resulting
stability estimate holds after conditional averaging, so the
pathwise continuity argument used by Li and Wu~\cite{LW26} for the
KdV equation does not apply directly.

We use a stopping-time argument to turn a local conditional moment
estimate into a global error bound. Let \(e_n=U^n-u_N(t_n)\).
Suppose that for some \(p>1\) and
\(0<\epsilon<1\),
\[
 \E_n\!\left[\left(h^2+\norm{e_{n+1}}{L^2(\T^3)}^2\right)^p\right]
 \le (1+C_p\lambda_n)
       \left(h^2+\norm{e_n}{L^2(\T^3)}^2\right)^p
\]
whenever \(\norm{e_n}{L^2(\T^3)}\le h^\epsilon\), with nonnegative
deterministic weights satisfying \(\sum_{n=0}^{J-1}\lambda_n\lesssim1\).
We stop the error at the first crossing of each level up to
\(h^\epsilon\). Markov's inequality bounds the probability of crossing
\(h^\epsilon\) by \(O(h^{2p(1-\epsilon)})\). Integrating the tail
bound below this threshold and using the uniform mass bound above
it gives
\[
 \E\max_{0\le n\le J}\norm{e_n}{L^2(\T^3)}^2
 \lesssim_p h^2+h^{2p(1-\epsilon)}.
\]
Thus a higher moment compensates for a smaller stability neighbourhood.
First-order strong convergence in time follows if
\(p(1-\epsilon)\ge1\) (for the present scheme, we choose \(\epsilon=5/6\)).

Sections~\ref{sec:preliminaries} and~\ref{sec:derivation} present
the preliminary estimates and the derivation of the method.
Sections~\ref{sec:local-error} and~\ref{sec:stability} address
consistency and stability, respectively. Section~\ref{sec:main-proof}
completes the proof of Theorem~\ref{thm:global-unit-cutoff}.
Numerical experiments and conclusions are presented in
Sections~\ref{sec:numerical-experiments} and~\ref{sec:conclusion}, respectively.

\section{Preliminaries}\label{sec:preliminaries}
\subsection{Notations}\label{sec:notations}

We write $X\lesssim Y$ or $Y\gtrsim X$ to indicate $X\leqslant CY$ for some constant $C>0. $
    We use the notation $X\sim Y$ to denote $X\lesssim Y\lesssim X. $
    We also use $O(Y)$ to denote any quantity $X$ such that $|X|\lesssim Y $ and use $o(Y)$ to denote any quantity $X$ such that $X/Y\rightarrow 0$ if $Y\rightarrow 0. $
    Throughout the whole paper, the letter $C$ will denote various positive constants which are of no importance in our analysis.  Further, we denote $
a\wedge b:=\min\{a,b\}.$

We use the normalized measure \(\dd\mu=(2\pi)^{-3}\dd x\) on \(\T^3\).
The Fourier coefficients and Sobolev norms are
\begin{equation}\label{eq:fourier-Sobolev}
 \begin{aligned}
 \widehat f(k)&=\int_{\T^3}f(x)e^{-\ii k\cdot x}\dd\mu(x),\qquad
          k\in\mathbb Z^3,\\
 \norm{f}{H^s(\T^3)}^2
   &=\sum_{k\in\mathbb Z^3}(1+|k|^2)^s|\widehat f(k)|^2.
 \end{aligned}
\end{equation}
For \(1\le p<\infty\), define
\[
 \norm{f}{L^p(\T^3)}
 =\left(\int_{\T^3}|f(x)|^p\dd\mu(x)\right)^{1/p},
 \qquad
 \norm{f}{L^\infty(\T^3)}
 =\operatorname*{ess\,sup}_{x\in\T^3}|f(x)|.
\]
In particular,
\[
 \norm{f}{L^2(\T^3)}^2=\sum_k|\widehat f(k)|^2,\qquad
 \widehat{S(t)f}(k)=e^{-\ii t|k|^2}\widehat f(k).
\]
For \(f,g\in L^2(\T^3)\), define
\[
 \langle f,g\rangle_{L^2(\T^3)}
 =\int_{\T^3}\overline{f(x)}g(x)\dd\mu(x).
\]
Define
\begin{equation}\label{eq:projection}
 \begin{aligned}
 E_N&=\{k\in\mathbb Z^3:|k|_\infty\le N\},\\
 \mathcal E_N&=\Bigl\{\sum_{k\in E_N}c_ke^{\ii k\cdot x}:
                                      c_k\in\mathbb C\Bigr\},\\
 P_Nf&=\sum_{k\in E_N}\widehat f(k)e^{\ii k\cdot x},
                                      \qquad f\in L^2(\T^3),
 \end{aligned}
\end{equation}
where \(|k|_\infty=\max_{1\le j\le3}|k_j|\).
Thus \(\mathcal E_N\) is the finite-dimensional space of complex
trigonometric polynomials with frequencies in \(E_N\), and
\(P_N:L^2(\T^3)\to\mathcal E_N\) is the orthogonal projection.

Fix a radial \(\chi\in C_c^\infty(\R^3)\) such that
\(0\le\chi\le1\), \(\chi(\xi)=1\) for \(|\xi|\le1\), and
\(\chi(\xi)=0\) for \(|\xi|\ge2\). For dyadic
\(M=1,2,4,\ldots\), define
\begin{equation}\label{eq:dyadic-multipliers}
 \widehat{D_Mf}(k)=
 \begin{cases}
 \chi(k)\widehat f(k),&M=1,\\
 [\chi(k/M)-\chi(2k/M)]\widehat f(k),&M\ge2.
 \end{cases}
\end{equation}
Then
\[
 \begin{aligned}
 f&=\sum_{M=1,2,4,\ldots}D_Mf,\\
 \operatorname{supp}\widehat{D_1f}&\subset\{|k|\le2\},\\
 \operatorname{supp}\widehat{D_Mf}&\subset\{M/2\le|k|\le2M\},
                                                     \qquad M\ge2.
 \end{aligned}
\]
For \(f\in H^1(\T^3)\), the series converges in \(H^1(\T^3)\), and
\begin{equation}\label{eq:dyadic-square-sum}
 C^{-1}\norm{f}{H^1(\T^3)}^2
 \le\sum_{M=1,2,4,\ldots}M^2\norm{D_Mf}{L^2(\T^3)}^2
 \le C\norm{f}{H^1(\T^3)}^2.
\end{equation}

The variables \(\zeta_n\) are defined on a probability space
\((\Omega,\Ff,\Prob)\). We write
\begin{equation}\label{eq:probability-notation}
 \begin{aligned}
 I_n&=[t_n,t_{n+1}],\qquad r_n=t_n+h\zeta_n,\\
 \Ff_n&=\sigma(\zeta_0,\ldots,\zeta_{n-1}),\qquad
 \E_n[\,\cdot\,]=\E[\,\cdot\mid\Ff_n].
 \end{aligned}
\end{equation}
Here \(\Ff_0\) is the trivial sigma-algebra. Conditional on \(\Ff_n\),
the variable \(h\zeta_n\) is uniform on \([0,h]\).
The notation \(A\lesssim B\) means \(A\le CB\), with constants
independent of \(h,N,n\). Any further dependence is indicated by
subscripts.
\subsection{Strichartz estimates}\label{sec:space-time-estimates}

For \(J=[a,a+\delta]\), \(0<\delta\le1\), define
\[
 \begin{aligned}
 X(J)&=C(J;H^1(\T^3))\cap L^{18/5}(J;L^\infty(\T^3)),\\
 \norm{z}{X(J)}&=\norm{z}{C(J;H^1(\T^3))}
                  +\norm{z}{L^{18/5}(J;L^\infty(\T^3))}.
 \end{aligned}
\]

We first collect the periodic Strichartz estimates needed for the
solution bounds and the cubic estimates below.

\begin{lemma}[Periodic Strichartz estimates]\label{lem:space-time-estimates}
Let \(p>10/3\), \(M\ge1\), and let the Fourier support of \(f\)
lie in a cube of side \(O(M)\). Then
\begin{equation}\label{eq:periodic-Strichartz}
 \norm{S(t)f}{L^p(J\times\T^3)}
       \le C_p M^{3/2-5/p}\norm{f}{L^2(\T^3)}.
\end{equation}
Moreover, for \(J=[a,a+\delta]\) and \(\mathcal P=I\) or \(P_N\),
\begin{equation}\label{eq:spatial-linear-mapping}
 \begin{aligned}
 \norm{S(t-a)f}{X(J)}&\le C_1\norm{f}{H^1(\T^3)},\\
 \norm{\int_a^t S(t-s)\mathcal P g(s)\dd s}{X(J)}
 &\le C_1\norm{g}{L^1(J;H^1(\T^3))}.
 \end{aligned}
\end{equation}
The constants are independent of \(a,\delta,N\) and the center of the cube.
\end{lemma}

\begin{proof}
Estimate \eqref{eq:periodic-Strichartz} is the periodic Strichartz
estimate of Killip and Vi\c{s}an~\cite{KV}.
Choose \(k_0\in\mathbb Z^3\) so that
\(f_0(x)=e^{-\ii k_0\cdot x}f(x)\) has Fourier support in
\(\{k:|k|_\infty\le C M\}\). Then
\[
 S(t)f(x)
 =e^{\ii k_0\cdot x-\ii t|k_0|^2}(S(t)f_0)(x-2tk_0),
\]
and hence
\[
 \begin{aligned}
 \norm{S(t)f}{L^p(J\times\T^3)}
 &=\norm{S(t)f_0}{L^p(J\times\T^3)}\\
 &\le C_p M^{3/2-5/p}\norm{f_0}{L^2(\T^3)}
 =C_p M^{3/2-5/p}\norm{f}{L^2(\T^3)}.
 \end{aligned}
\]
Bernstein and \eqref{eq:periodic-Strichartz} give
\begin{align*}
 \norm{S(t)D_Mf}{L^{18/5}(J;L^\infty(\T^3))}
 &\lesssim M^{5/6}\norm{S(t)D_Mf}{L^{18/5}(J\times\T^3)}\\
 &\lesssim M^{17/18}\norm{D_Mf}{L^2(\T^3)}
 =M^{-1/18}\,M\norm{D_Mf}{L^2(\T^3)}.
\end{align*}
Cauchy--Schwarz in \(M=1,2,4,\ldots\) yields
\begin{equation}\label{eq:spatial-free-linear}
 \begin{aligned}
 \norm{S(t)f}{L^{18/5}(J;L^\infty(\T^3))}
 &\lesssim\Big(\sum_{M}M^{-1/9}\Big)^{1/2}
       \Big(\sum_M M^2\norm{D_Mf}{L^2(\T^3)}^2\Big)^{1/2}
       \lesssim\norm{f}{H^1(\T^3)}.
 \end{aligned}
\end{equation}
Together with unitarity, this proves the first bound in
\eqref{eq:spatial-linear-mapping}. The second bound then follows from the first bound and Minkowski's inequality.
\end{proof}

\subsection{Uniform solution bounds}\label{sec:uniform-flows}

The following bounds for the exact and Galerkin solutions are uniform
in \(N\) and will be used in the error estimates.

\begin{lemma}\label{lem:uniform-flows}
Let \(R_0\ge1\), \(T>0\), and \(\norm{u_0}{H^1(\T^3)}\le R_0\).
For \(\mathcal P=I\) or \(P_N\), let \(z_{\mathcal P}\) solve
\[
 \ii\partial_tz_{\mathcal P}+\Delta z_{\mathcal P}
      =\mathcal PF(z_{\mathcal P}),\qquad
 z_{\mathcal P}(0)=\mathcal Pu_0.
\]
These solutions are global and satisfy
\begin{align}
 \sup_{t\ge0}\norm{z_{\mathcal P}(t)}{H^1(\T^3)}
 &\le R:=C_*(R_0+R_0^2),\label{eq:uniform-flow-energy}\\
 \norm{z_{\mathcal P}}{L^{18/5}(0,T;L^\infty(\T^3))}
 &+\int_0^T\norm{F(z_{\mathcal P}(t))}{H^1(\T^3)}\dd t
 \le C_{R_0,T}.\label{eq:uniform-flow-integrals}
\end{align}
The constants are independent of \(N\) and \(\mathcal P\).
\end{lemma}

\begin{proof}
Write \(z=z_{\mathcal P}\). Since \(\mathcal P^2=\mathcal P\) and
\(\mathcal P\Delta=\Delta\mathcal P\), the function
\(w=(I-\mathcal P)z\) satisfies
\[
 \begin{cases}
 \ii\partial_tw+\Delta w=(I-\mathcal P)\mathcal PF(z)=0,\\
 w(0)=(I-\mathcal P)\mathcal Pu_0=0.
 \end{cases}
\]
Consequently, $w(t)\equiv 0$ and thus $z(t)=\mathcal Pz(t)$. Thus, for both choices of
\(\mathcal P\),
\[
 \norm{z_{\mathcal P}(t)}{L^2(\T^3)}^2
     =\norm{\mathcal Pu_0}{L^2(\T^3)}^2,\qquad
 \mathcal H(z_{\mathcal P}(t))=\mathcal H(\mathcal Pu_0).
\]
It follows that
\begin{equation}\label{eq:spatial-Galerkin-energy}
 \begin{aligned}
 \sup_{t\ge0}\norm{z_{\mathcal P}(t)}{H^1(\T^3)}^2
 &\le\norm{\mathcal Pu_0}{L^2(\T^3)}^2+2\mathcal H(\mathcal Pu_0)\\
 &\le C(R_0^2+R_0^4).
 \end{aligned}
\end{equation}
Then by the standard local theory,  this bound gives the global well-posedness. This proves
\eqref{eq:uniform-flow-energy} for both choices of \(\mathcal P\).
On \(J=[a,a+\delta]\), \(0<\delta\le1\),
Lemma~\ref{lem:space-time-estimates}, the product rule, and
H\"older's inequality give
\begin{align*}
 \norm{z_{\mathcal P}}{X(J)}
 &\le C_1R+C\norm{F(z_{\mathcal P})}{L^1(J;H^1(\T^3))}\\
 &\le C_1R+C\delta^{4/9}R
       \norm{z_{\mathcal P}}{L^{18/5}(J;L^\infty(\T^3))}^2.
\end{align*}
Choose \(\delta_R\in(0,1]\) so that
\(\delta_R^{4/9}R^2\le c\), with \(c>0\) sufficiently small.
The standard continuity argument yields, whenever \(|J|\le\delta_R\),
\[
 \norm{z_{\mathcal P}}{X(J)}\le2C_1R,\qquad
 \int_J\norm{F(z_{\mathcal P}(t))}{H^1(\T^3)}\dd t
       \le C\delta_R^{4/9}R^3,
\]
uniformly in \(a,N\) and \(\mathcal P\).
Partitioning \([0,T]\) into at most \(\lceil T/\delta_R\rceil\)
such intervals and summing proves \eqref{eq:uniform-flow-integrals}.
\end{proof}

\subsection{Half-order time regularity}\label{sec:half-time}

Put \(P=2\pi\) and \(\T_P=\mathbb R/(P\mathbb Z)\). For a
\(P\)-periodic \(L^2(\T^3)\)-valued function, set
\[
 \begin{aligned}
 \widehat g_t(m)&=\frac1P\int_0^P g(t)e^{-\ii mt}\dd t,\\
 \norm{g}{H^{1/2}(\T_P;L^2(\T^3))}^2
 &=\sum_{m\in\mathbb Z}(1+m^2)^{1/2}
                         \norm{\widehat g_t(m)}{L^2(\T^3)}^2.
 \end{aligned}
\]
For an interval \(I\), write
\begin{equation}\label{eq:half-time-seminorm}
 |g|_{\dot H^{1/2}(I;L^2(\T^3))}^2
 =\int_I\int_I
       \frac{\norm{g(t)-g(s)}{L^2(\T^3)}^2}{|t-s|^2}\dd s\dd t.
\end{equation}
Define
\[
 \mathcal T_t(f_1,f_2,f_3)
 =S(-t)\bigl[S(t)f_1\overline{S(t)f_2}S(t)f_3\bigr].
\]
The identity \(S(t+P)=S(t)\) makes \(\mathcal T_t\) \(P\)-periodic.
Time norms and seminorms below are taken in \(t\).

To estimate the randomized quadrature error, we first establish
half-order time regularity for the frozen cubic.

\begin{lemma}[Frozen cubic estimate]\label{lem:half-time-cubic}
For \(f_j\in H^1(\T^3)\), \(j=1,2,3\),
\begin{equation}\label{eq:half-time-cubic}
 \norm{\mathcal T_t(f_1,f_2,f_3)}
       {H^{1/2}(\T_P;L^2(\T^3))}
 \le C\prod_{j=1}^3\norm{f_j}{H^1(\T^3)}.
\end{equation}
Consequently, for every \(T>0\),
\begin{equation}\label{eq:half-time-cubic-interval}
 |\mathcal T_t(f_1,f_2,f_3)|
       _{\dot H^{1/2}((0,T);L^2(\T^3))}
 \le C_T\prod_{j=1}^3\norm{f_j}{H^1(\T^3)}.
\end{equation}
\end{lemma}

\begin{proof}
We first take the inputs to be trigonometric polynomials. Define
\[
 \widehat{\Lambda_t^{1/2}w}_t(m)
       =(1+m^2)^{1/4}\widehat w_t(m).
\]
By Plancherel and duality, it suffices to prove, for every
\(g\in L^2((0,P)\times\T^3)\),
\begin{equation}\label{eq:half-time-dual-target}
 \left|\int_0^P
   \left\langle g(t),\Lambda_t^{1/2}
                 \mathcal T_t(f_1,f_2,f_3)\right\rangle_{L^2(\T^3)}
       \dd t\right|
 \lesssim\norm{g}{L^2((0,P)\times\T^3)}
                 \prod_{j=1}^3\norm{f_j}{H^1(\T^3)}.
\end{equation}
Set \(\mathcal D=\{2^i:i\in\mathbb N_0\}\),
\(f_{j,M}=D_Mf_j\), and
\[
 B_{\boldsymbol M}(t)
 =S(t)f_{1,M_1}\overline{S(t)f_{2,M_2}}S(t)f_{3,M_3},\qquad
 b_j(M)=M\norm{f_{j,M}}{L^2(\T^3)}.
\]
All frequency sums below are over \(\mathcal D\).
We treat \(M_1\ge M_2\ge M_3\); the other orderings are handled
with the corresponding permutations of conjugations.

Partition \(\mathbb Z^3\) into disjoint cubes \(C\) of side \(M_2\)
and let \(P_C\) be the associated Fourier projections. Put
\(C^*=C+[-4M_2,4M_2]^3\). Then
\[
 \operatorname{supp}\widehat{
   S(t)P_Cf_{1,M_1}\overline{S(t)f_{2,M_2}}S(t)f_{3,M_3}}
       \subset C^*,\qquad
 \sup_{k\in\mathbb Z^3}\sum_C\ind_{C^*}(k)\lesssim1.
\]
If the highest-frequency factor is conjugated, replace \(C^*\) by
\(-C+[-4M_2,4M_2]^3\).
Thus, by spatial Plancherel,
Lemma~\ref{lem:space-time-estimates} with \(p=4\) and Bernstein,
\begin{align}
 &\norm{B_{\boldsymbol M}}{L^2((0,P)\times\T^3)}^2\notag\\
 &\quad\lesssim\sum_C
   \norm{S(t)P_Cf_{1,M_1}}{L^4((0,P)\times\T^3)}^2
   \norm{S(t)f_{2,M_2}}{L^4((0,P)\times\T^3)}^2
   \norm{S(t)f_{3,M_3}}{L^\infty((0,P)\times\T^3)}^2\notag\\
 &\quad\lesssim M_2M_3^3
                  \prod_{j=1}^3\norm{f_{j,M_j}}{L^2(\T^3)}^2.
 \label{eq:half-time-dyadic-product}
\end{align}
Here \([0,P]\) is covered by finitely many intervals of length at most one.

In the original input order, the frequencies satisfy
\[
 \begin{aligned}
 k&=k_1-k_2+k_3,\\
 m&=|k|^2-|k_1|^2+|k_2|^2-|k_3|^2
     =2(k_1-k_2)\cdot(k_3-k_2),\qquad |m|\lesssim M_1^2.
 \end{aligned}
\]
Let \(\Pi_M\) be the spatial Fourier projection onto
\(A_M=\{k\in\mathbb Z^3:M/4\le|k|\le3M\}\), and set
\(d(M)=\norm{\Pi_Mg}{L^2((0,P)\times\T^3)}\).
Since the annuli \(A_M\) have bounded overlap,
\[
 \norm{d}{\ell^2(\mathcal D)}^2
 =\int_0^P\sum_{k\in\mathbb Z^3}
          |\widehat g(t,k)|^2\sum_M\ind_{A_M}(k)\dd t
 \lesssim\norm{g}{L^2((0,P)\times\T^3)}^2.
\]
For \(M_1\ge16M_2\),
\[
 \operatorname{supp}\widehat{B_{\boldsymbol M}(t)}\subset A_{M_1}.
\]
Consequently, temporal Plancherel, Cauchy--Schwarz, and
\eqref{eq:half-time-dyadic-product} give
\begin{equation}\label{eq:half-time-dyadic-bound}
 \begin{aligned}
 &\left|\int_0^P
   \left\langle g(t),\Lambda_t^{1/2}
                    S(-t)B_{\boldsymbol M}(t)\right\rangle_{L^2(\T^3)}
           \dd t\right|\\
 &\quad\lesssim
  \left(\frac{M_3}{M_2}\right)^{1/2}\prod_{j=1}^3b_j(M_j)
  \begin{cases}
    d(M_1),&M_1\ge16M_2,\\
    \norm{g}{L^2((0,P)\times\T^3)},&M_1<16M_2.
  \end{cases}
 \end{aligned}
\end{equation}
Here \(|m|\lesssim M_1^2\) bounds the multiplier
\((1+m^2)^{1/4}\) by \(CM_1\).

Put
\[
 c(M)=\sum_{K\le M}\left(\frac K M\right)^{1/2}b_3(K).
\]
Young's inequality gives
\[
 \norm{c}{\ell^2(\mathcal D)}
 \le\left(\sum_{l\ge0}2^{-l/2}\right)
                          \norm{b_3}{\ell^2(\mathcal D)}.
\]
Summing \eqref{eq:half-time-dyadic-bound} and applying
Cauchy--Schwarz, we obtain
\begin{align*}
 &\left|\int_0^P\left\langle g(t),\Lambda_t^{1/2}
        \sum_{M_1\ge M_2\ge M_3}S(-t)B_{\boldsymbol M}(t)
                  \right\rangle_{L^2(\T^3)}\dd t\right|\\
 &\quad\lesssim
  \sum_{M_1}b_1(M_1)d(M_1)
                  \sum_{M_2\le M_1/16}b_2(M_2)c(M_2)\\
 &\qquad\quad+
  \norm{g}{L^2((0,P)\times\T^3)}
       \sum_{M_2\le M_1<16M_2}b_1(M_1)b_2(M_2)c(M_2)\\
 &\quad\lesssim
  \left[\norm{d}{\ell^2(\mathcal D)}\norm{c}{\ell^2(\mathcal D)}
       +\norm{g}{L^2((0,P)\times\T^3)}
                                 \norm{c}{\ell^\infty(\mathcal D)}\right]
       \prod_{j=1}^2\norm{b_j}{\ell^2(\mathcal D)}\\
 &\quad\lesssim\norm{g}{L^2((0,P)\times\T^3)}
                     \prod_{j=1}^3\norm{b_j}{\ell^2(\mathcal D)}.
\end{align*}
Summing the input orderings and using \eqref{eq:dyadic-square-sum}
proves \eqref{eq:half-time-dual-target}, and hence
\eqref{eq:half-time-cubic}, for polynomials. Density and
\(H^1(\T^3)\hookrightarrow L^6(\T^3)\) give the general case.

Finally, periodicity and Plancherel give
\begin{align}
 |g|_{\dot H^{1/2}((0,T);L^2(\T^3))}^2
 &=2\int_0^T\frac1{r^2}\int_0^{T-r}
             \norm{g(s+r)-g(s)}{L^2(\T^3)}^2\dd s\dd r\notag\\
 &\le C_T\sum_{m\in\mathbb Z}\norm{\widehat g_t(m)}{L^2(\T^3)}^2
                     \int_0^T\frac{\min\{4,m^2r^2\}}{r^2}\dd r\notag\\
 &\le C_T\sum_{m\in\mathbb Z}(1+|m|)
                              \norm{\widehat g_t(m)}{L^2(\T^3)}^2.
 \label{eq:periodic-to-interval-half}
\end{align}
Taking \(g(t)=\mathcal T_t(f_1,f_2,f_3)\) proves
\eqref{eq:half-time-cubic-interval}.
\end{proof}

We next use the variation of the frozen inputs to sum the cellwise
time seminorms that enter the quadrature variances.

\begin{lemma}[Piecewise frozen cubic estimate]\label{lem:broken-half-time}
Let \(J\ge1\) be an integer, \(h>0\), \(Jh\le T\), and let
\(v:\{t_0,\ldots,t_{J-1}\}\to H^1(\T^3)\). Set
\[
 B_h=\norm{v(t_0)}{H^1(\T^3)}
            +\sum_{j=1}^{J-1}\norm{v(t_j)-v(t_{j-1})}{H^1(\T^3)}.
\]
Then
\begin{equation}\label{eq:broken-half-time}
 \sum_{n=0}^{J-1}
 |\mathcal T_t(v(t_n),v(t_n),v(t_n))|
       _{\dot H^{1/2}(I_n;L^2(\T^3))}^2
 \le C_T B_h^6.
\end{equation}
The constant is independent of \(h,J\) and the grid values of \(v\).
\end{lemma}

\begin{proof}
Put \(d_0=v(t_0)\) and \(d_j=v(t_j)-v(t_{j-1})\) for \(1\le j<J\).
Expanding \(v(t_n)=\sum_{j=0}^n d_j\) gives, for \(t,s\in I_n\),
\begin{align*}
 &\mathcal T_t(v(t_n),v(t_n),v(t_n))-\mathcal T_s(v(t_n),v(t_n),v(t_n))\\
 &\quad=\sum_{i_1,i_2,i_3\le n}
   [\mathcal T_t(d_{i_1},d_{i_2},d_{i_3})
    -\mathcal T_s(d_{i_1},d_{i_2},d_{i_3})].
\end{align*}
Minkowski in the Hilbert direct sum of the cellwise
difference-quotient spaces gives
\begin{align*}
 &\left(\sum_{n=0}^{J-1}
 |\mathcal T_t(v(t_n),v(t_n),v(t_n))|
       _{\dot H^{1/2}(I_n;L^2(\T^3))}^2\right)^{1/2}\\
 &\quad\le\sum_{i_1,i_2,i_3=0}^{J-1}
 \left(\sum_{n=\max\{i_1,i_2,i_3\}}^{J-1}
 |\mathcal T_t(d_{i_1},d_{i_2},d_{i_3})|
       _{\dot H^{1/2}(I_n;L^2(\T^3))}^2\right)^{1/2}\\
 &\quad\le\sum_{i_1,i_2,i_3=0}^{J-1}
 |\mathcal T_t(d_{i_1},d_{i_2},d_{i_3})|
       _{\dot H^{1/2}((0,T);L^2(\T^3))}\\
 &\quad\le C_T\sum_{i_1,i_2,i_3=0}^{J-1}
                    \prod_{l=1}^3\norm{d_{i_l}}{H^1(\T^3)}
 =C_T B_h^3.
\end{align*}
The second inequality uses disjointness of the cells; the third is
\eqref{eq:half-time-cubic-interval}. Squaring proves
\eqref{eq:broken-half-time}.
\end{proof}

\subsection{Variance and martingale estimates}\label{sec:martingale-maximal}

The following variance identity will be used to estimate the randomized
quadrature error.

\begin{lemma}[Hilbert-space variance identity]\label{lem:Hilbert-variance}
Let \(H\) be a real or complex Hilbert space, \(h>0\), and
\(g\in L^2(0,h;H)\). Set
\[
 \bar g=\frac1h\int_0^h g(s)\dd s.
\]
Then
\begin{equation}\label{eq:Hilbert-variance}
 \int_0^h\norm{g(s)-\bar g}{H}^2\dd s
 =\frac1{2h}\int_0^h\int_0^h
                          \norm{g(s)-g(r)}{H}^2\dd r\dd s.
\end{equation}
\end{lemma}

\begin{proof}
Since \(\int_0^h g(s)\dd s=h\bar g\), expansion of the square gives
\begin{align*}
 \int_0^h\norm{g(s)-\bar g}{H}^2\dd s
 &=\int_0^h\norm{g(s)}{H}^2\dd s
       -2\operatorname{Re}\left\langle\int_0^h g(s)\dd s,
                                                \bar g\right\rangle_H
       +h\norm{\bar g}{H}^2\\
 &=\int_0^h\norm{g(s)}{H}^2\dd s-h\norm{\bar g}{H}^2.
\end{align*}
Moreover, Cauchy--Schwarz gives
\[
 \int_0^h\int_0^h|\langle g(s),g(r)\rangle_H|\dd r\dd s
 \le\left(\int_0^h\norm{g(s)}{H}\dd s\right)^2
 \le h\int_0^h\norm{g(s)}{H}^2\dd s<\infty.
\]
Thus Fubini and expansion of the squared difference yield
\begin{align*}
 &\frac1{2h}\int_0^h\int_0^h\norm{g(s)-g(r)}{H}^2\dd r\dd s\\
 &\quad=\int_0^h\norm{g(s)}{H}^2\dd s
       -\frac1h\operatorname{Re}
          \left\langle\int_0^h g(s)\dd s,
                       \int_0^h g(r)\dd r\right\rangle_H\\
 &\quad=\int_0^h\norm{g(s)}{H}^2\dd s-h\norm{\bar g}{H}^2.
\end{align*}
This proves \eqref{eq:Hilbert-variance}.
\end{proof}

The following martingale inequality bounds the maximum of the
accumulated quadrature error in terms of the sum of its variances.

\begin{lemma}\label{lem:martingale-L2-maximal}
Let \(H\) be a real or complex Hilbert space and
\((\mathcal G_n)_{n=0}^J\) a filtration. Suppose that
\(D_n\in L^2(\Omega;H)\) is \(\mathcal G_{n+1}\)-measurable and
\(\E[D_n\mid\mathcal G_n]=0\). Then
\begin{equation}\label{eq:martingale-L2-maximal}
 \E\max_{0\le m\le J}\left\|\sum_{n=0}^{m-1}D_n\right\|_H^2
 \le4\sum_{n=0}^{J-1}\E\norm{D_n}{H}^2.
\end{equation}
\end{lemma}

\begin{proof}
Set \(M_m=\sum_{n<m}D_n\) and
\(M_* =\max_{0\le m\le J}\norm{M_m}{H}\).
Since \(M_*\le\sum_{n<J}\norm{D_n}{H}\), one has
\(M_*\in L^2(\Omega)\).
For \(n<l\), \(D_n\) is \(\mathcal G_l\)-measurable, and hence
\[
 \E\langle D_n,D_l\rangle_H
 =\E\langle D_n,\E[D_l\mid\mathcal G_l]\rangle_H=0,
 \qquad
 \E\norm{M_J}{H}^2=\sum_{n=0}^{J-1}\E\norm{D_n}{H}^2.
\]
For \(\lambda>0\), let
\(\tau_\lambda=\min\{m:\norm{M_m}{H}>\lambda\}\), with
\(\tau_\lambda=\infty\) if this set is empty.
Conditional Jensen and the martingale property give
\begin{align*}
 \lambda\Prob(M_*>\lambda)
 &\le\sum_{m=0}^J\E[\ind_{\{\tau_\lambda=m\}}\norm{M_m}{H}]\\
 &\le\sum_{m=0}^J\E[\ind_{\{\tau_\lambda=m\}}
                         \E[\norm{M_J}{H}\mid\mathcal G_m]]
 =\E[\norm{M_J}{H}\ind_{\{M_*>\lambda\}}].
\end{align*}
Integrating in \(\lambda\) yields
\[
 \E M_*^2\le2\E[\norm{M_J}{H}M_*]
 \le2(\E\norm{M_J}{H}^2)^{1/2}(\E M_*^2)^{1/2}.
\]
This and the preceding orthogonality identity prove
\eqref{eq:martingale-L2-maximal}.
\end{proof}

\subsection{A space-time estimate for the nonlinear phase}\label{sec:phase-tools}

The following space-time estimate controls the quintic terms in the
nonlinear phase error.

\begin{lemma}[Frozen \(L^{10}\) estimate]\label{lem:frozen-L10}
Under the assumptions of Lemma~\ref{lem:broken-half-time},
\begin{equation}\label{eq:frozen-L10}
 \left(\sum_{n=0}^{J-1}\int_{I_n}
       \norm{S(t)v(t_n)}{L^{10}(\T^3)}^{10}\dd t\right)^{1/10}
 \le C_T B_h.
\end{equation}
The constant is independent of \(h,J\) and any Fourier cutoff.
\end{lemma}

\begin{proof}
Spatial Littlewood--Paley theory, Minkowski, and
Lemma~\ref{lem:space-time-estimates} with \(p=10\) give
\begin{align*}
 \norm{S(t)f}{L^{10}((0,T)\times\T^3)}^2
 &\lesssim\left\|\sum_M|S(t)D_Mf|^2\right\|_{L^5((0,T)\times\T^3)}\\
 &\le\sum_M\norm{S(t)D_Mf}{L^{10}((0,T)\times\T^3)}^2\\
 &\le C_T\sum_M M^2\norm{D_Mf}{L^2(\T^3)}^2
 \le C_T\norm{f}{H^1(\T^3)}^2.
\end{align*}
Here \([0,T]\) is covered by finitely many intervals of length at most one.
Put \(d_0=v(t_0)\) and \(d_j=v(t_j)-v(t_{j-1})\) for \(1\le j<J\).
For \(t\in I_n\), up to endpoints,
\[
 S(t)v(t_n)
 =\sum_{j=0}^{J-1}\ind_{[t_j,Jh)}(t)S(t)d_j.
\]
Thus Minkowski yields
\begin{align*}
 &\left(\sum_{n=0}^{J-1}\int_{I_n}
       \norm{S(t)v(t_n)}{L^{10}(\T^3)}^{10}\dd t\right)^{1/10}\\
 &\quad\le\sum_{j=0}^{J-1}
       \norm{S(t)d_j}{L^{10}((t_j,Jh)\times\T^3)}
 \le C_T\sum_{j=0}^{J-1}\norm{d_j}{H^1(\T^3)}
 =C_T B_h.
\end{align*}
\end{proof}

\section{Derivation of the numerical method}\label{sec:derivation}

We first discretize \eqref{eq:pde} in space. Let \(u_N(t)\in\mathcal E_N\)
solve the Galerkin system
\begin{equation}\label{eq:main-Galerkin-definition}
 \ii\partial_tu_N+\Delta u_N=P_NF(u_N),\qquad u_N(0)=P_Nu_0.
\end{equation}
Here \(u_N\) is the solution of the truncated equation and generally
differs from \(P_Nu\). Duhamel's formula gives
\begin{equation}\label{eq:deriv-Duhamel}
 u_N(t_{n+1})=S(h)u_N(t_n)
       -\ii S(h)\int_0^h S(-s)P_NF(u_N(t_n+s))\dd s.
\end{equation}
Replacing \(u_N(t_n+s)\) inside the nonlinearity by
\(S(s)u_N(t_n)\) gives
\begin{equation}\label{eq:deriv-freezing}
 u_N(t_{n+1})=S(h)u_N(t_n)
       -\ii S(h)\int_0^h G_n(s)\dd s+R_{1,n},
\end{equation}
where
\begin{equation}\label{eq:deriv-freezing-defect}
 \begin{aligned}
 G_n(s)&=S(-s)P_NF(S(s)u_N(t_n)),\\
 R_{1,n}&=-\ii S(h)\int_0^h S(-s)P_N
       [F(u_N(t_n+s))-F(S(s)u_N(t_n))]\dd s.
 \end{aligned}
\end{equation}
We approximate the integral by a single sample at \(s=h\zeta_n\)
and define
\begin{equation}\label{eq:deriv-quadrature-defect}
 R_{2,n}=-\ii S(h)\left[\int_0^hG_n(s)\dd s-hG_n(h\zeta_n)\right].
\end{equation}
With \(w_n=S(\zeta_nh)u_N(t_n)\in\mathcal E_N\), the group property gives
\begin{equation}\label{eq:deriv-Euler}
 \begin{aligned}
 u_N(t_{n+1})
 &=S(h)u_N(t_n)-\ii hS((1-\zeta_n)h)P_NF(w_n)+R_{1,n}+R_{2,n}\\
 &=S((1-\zeta_n)h)P_N[(1-\ii h|w_n|^2)w_n]+R_{1,n}+R_{2,n}.
 \end{aligned}
\end{equation}
Replacing the nonlinear factor by \(\mathcal N_h(w_n)\) introduces
\begin{equation}\label{eq:deriv-exponential-defect}
 R_{3,n}=S((1-\zeta_n)h)P_N[w_n-\ii hF(w_n)-\mathcal N_h(w_n)].
\end{equation}
Thus
\begin{equation}\label{eq:deriv-full-defect}
 u_N(t_{n+1})=S((1-\zeta_n)h)P_N\mathcal N_h(S(\zeta_nh)u_N(t_n))
                  +R_{1,n}+R_{2,n}+R_{3,n}.
\end{equation}
Omitting the three remainders and replacing \(u_N(t_n)\) by \(U^n\)
gives the projected splitting method \eqref{eq:exactmethod}.

\section{Local error analysis}\label{sec:local-error}

We separate the total error into the spatial Galerkin error and the
time-discretization error,
\begin{equation}\label{eq:total-error-decomposition}
 u(t_n)-U^n=[u(t_n)-u_N(t_n)]+[u_N(t_n)-U^n].
\end{equation}

\subsection{Spatial Galerkin approximation}\label{sec:spatial-error}

\begin{proposition}[Spatial Galerkin error]\label{prop:Galerkin-spatial}
Let \(R_0\ge1\), \(T>0\), and \(\norm{u_0}{H^1(\T^3)}\le R_0\).
Let \(u\) and \(u_N\) solve \eqref{eq:pde} and
\eqref{eq:main-Galerkin-definition}, respectively. Then, for every
integer \(N\ge1\),
\begin{equation}\label{eq:Galerkin-spatial-error}
 \sup_{0\le t\le T}\norm{u(t)-u_N(t)}{L^2(\T^3)}
       \le C_{R_0,T}N^{-1}.
\end{equation}
The constant is independent of \(N\) and of the datum in the stated
\(H^1(\T^3)\) ball.
\end{proposition}

\begin{proof}
Set \(e_N=u-u_N\). The difference of the Duhamel formulas is
\begin{equation}\label{eq:spatial-error-equation}
 \begin{aligned}
 e_N(t)&=S(t)(I-P_N)u_0\\
 &\quad-\ii\int_0^tS(t-s)
       \bigl\{P_N[F(u(s))-F(u_N(s))]+(I-P_N)F(u(s))\bigr\}\dd s.
 \end{aligned}
\end{equation}
By Lemma~\ref{lem:uniform-flows},
\begin{equation}\label{eq:spatial-uniform-integrals}
 \begin{aligned}
 A_T&:=\int_0^T\bigl(\norm{u(t)}{L^\infty(\T^3)}^2
                    +\norm{u_N(t)}{L^\infty(\T^3)}^2\bigr)\dd t
                    \le C_{R_0,T},\\
 B_T&:=\int_0^T\norm{F(u(t))}{H^1(\T^3)}\dd t\le C_{R_0,T}.
 \end{aligned}
\end{equation}
Here the first bound follows by the H\"older inequality in time.
Using the Bernstein inequality, 
\(\norm{(I-P_N)f}{L^2(\T^3)}\le N^{-1}\norm{f}{H^1(\T^3)}\) in
\eqref{eq:spatial-error-equation}, we obtain
\begin{align*}
 \norm{e_N(t)}{L^2(\T^3)}
 &\le N^{-1}(R_0+B_T)\\
 &\quad+C\int_0^t
       \bigl(\norm{u(s)}{L^\infty(\T^3)}^2
             +\norm{u_N(s)}{L^\infty(\T^3)}^2\bigr)
       \norm{e_N(s)}{L^2(\T^3)}\dd s.
\end{align*}
Gronwall's inequality yields
\[
 \sup_{0\le t\le T}\norm{e_N(t)}{L^2(\T^3)}
 \le N^{-1}(R_0+B_T)e^{CA_T}\le C_{R_0,T}N^{-1}.
\]
This finishes the proof of the proposition.
\end{proof}

\subsection{Free-evolution replacement}\label{sec:R1-estimate}

We estimate the accumulated error caused by replacing the Galerkin
solution inside the nonlinearity by its free evolution.

\begin{proposition}\label{prop:R1-estimate}
Let \(R_0\ge1\), \(T>0\), and \(\norm{u_0}{H^1(\T^3)}\le R_0\).
For integers \(N,J\ge1\) and \(h>0\) with \(Jh\le T\),
\begin{equation}\label{eq:R1-sum-bound}
 \sum_{n=0}^{J-1}\norm{R_{1,n}}{L^2(\T^3)}\le C_{R_0,T}h,
\end{equation}
where the constant is independent of \(h,N,J\).
\end{proposition}

\begin{proof}
Recall that
\[
 R_{1,n}=-\ii S(h)\int_0^hS(-s)P_N
       [F(u_N(t_n+s))-F(S(s)u_N(t_n))]\dd s.
\]
Duhamel's formula gives, for \(0\le s\le h\),
\[
 \norm{u_N(t_n+s)-S(s)u_N(t_n)}{H^1(\T^3)}
 \le\int_0^s\norm{F(u_N(t_n+r))}{H^1(\T^3)}\dd r.
\]
Using \(H^1(\T^3)\hookrightarrow L^6(\T^3)\) and
\eqref{eq:uniform-flow-energy} in the expression for \(R_{1,n}\),
we obtain
\begin{align*}
 \sum_{n=0}^{J-1}\norm{R_{1,n}}{L^2(\T^3)}
 &\le C_{R_0}\sum_{n=0}^{J-1}\int_0^h\int_0^s
                 \norm{F(u_N(t_n+r))}{H^1(\T^3)}\dd r\dd s\\
 &\le C_{R_0}h\int_0^{Jh}\norm{F(u_N(t))}{H^1(\T^3)}\dd t
 \le C_{R_0,T}h,
\end{align*}
where the last inequality follows from \eqref{eq:uniform-flow-integrals}.
\end{proof}

\subsection{Randomized quadrature}\label{sec:R2-estimate}

We estimate the accumulated randomized quadrature error by using its
conditional cancellation.

\begin{proposition}\label{prop:R2-estimate}
Let \(R_0\ge1\), \(T>0\), and let \(u_0\) be deterministic with
\(\norm{u_0}{H^1(\T^3)}\le R_0\).
For integers \(N,J\ge1\) and \(h>0\) with \(Jh\le T\),
\begin{equation}\label{eq:R2-propagated-maximal}
 \left(\E\max_{0\le m\le J}
 \left\|\sum_{n=0}^{m-1}S(t_m-t_{n+1})R_{2,n}\right\|
                     _{L^2(\T^3)}^2\right)^{1/2}
 \le C_{R_0,T}h,
\end{equation}
where the constant is independent of \(h,N,J\).
\end{proposition}

\begin{proof}
Recall that
\[
 \begin{aligned}
 R_{2,n}&=-\ii S(h)\left[\int_0^hG_n(s)\dd s-hG_n(h\zeta_n)\right],\\
 G_n(s)&=S(-s)P_NF(S(s)u_N(t_n)).
 \end{aligned}
\]
Set
\(\bar G_n=h^{-1}\int_0^hG_n(s)\dd s\).
For fixed \(N\), \(G_n\in C([0,h];L^2(\T^3))\), so
\(R_{2,n}\) is \(\Ff_{n+1}\)-measurable and belongs to
\(L^2(\Omega;L^2(\T^3))\).
Since \(G_n\) is deterministic and \(\zeta_n\) is independent of
\(\Ff_n\) and uniform on \([0,1]\),
\[
 \E_nG_n(h\zeta_n)=\bar G_n,\qquad \E_nR_{2,n}=0.
\]
Since \(R_{2,n}=\ii hS(h)[G_n(h\zeta_n)-\bar G_n]\), unitarity,
and Lemma~\ref{lem:Hilbert-variance} give
\begin{align*}
 \E_n\norm{R_{2,n}}{L^2(\T^3)}^2
 &=h^2\E_n\norm{G_n(h\zeta_n)-\bar G_n}{L^2(\T^3)}^2\\
 &=h\int_0^h\norm{G_n(s)-\bar G_n}{L^2(\T^3)}^2\dd s\\
 &=\frac12\int_0^h\int_0^h
                   \norm{G_n(s)-G_n(r)}{L^2(\T^3)}^2\dd r\dd s\\
 &\le\frac{h^2}{2}\int_0^h\int_0^h
       \frac{\norm{G_n(s)-G_n(r)}{L^2(\T^3)}^2}{|s-r|^2}\dd r\dd s\\
 &=\frac{h^2}{2}|G_n|_{\dot H^{1/2}((0,h);L^2(\T^3))}^2.
\end{align*}
Set \(v(t)=S(-t)u_N(t)\) for \(0\le t\le T\). Duhamel's formula gives
\[
 v(t_{j+1})-v(t_j)=-\ii\int_{I_j}S(-t)P_NF(u_N(t))\dd t.
\]
Consequently, Lemma~\ref{lem:uniform-flows} implies
\[
 \begin{aligned}
 B_h&:=\norm{v(t_0)}{H^1(\T^3)}
                +\sum_{j=1}^{J-1}\norm{v(t_j)-v(t_{j-1})}{H^1(\T^3)}\\
 &\le R_0+\int_0^{Jh}\norm{F(u_N(t))}{H^1(\T^3)}\dd t
 \le C_{R_0,T}.
 \end{aligned}
\]
The identity
\[
 S(-t_n)G_n(s)=P_N\mathcal T_{t_n+s}(v(t_n),v(t_n),v(t_n)),
                    \qquad 0\le s\le h,
\]
unitarity of \(S(t)\), and the contraction of \(P_N\), together with
Lemma~\ref{lem:broken-half-time}, yield
\begin{align*}
 \sum_{n=0}^{J-1}\E_n\norm{R_{2,n}}{L^2(\T^3)}^2
 &\le\frac{h^2}{2}\sum_{n=0}^{J-1}
                    |G_n|_{\dot H^{1/2}((0,h);L^2(\T^3))}^2\\
 &\le\frac{h^2}{2}\sum_{n=0}^{J-1}
 |\mathcal T_t(v(t_n),v(t_n),v(t_n))|
             _{\dot H^{1/2}(I_n;L^2(\T^3))}^2\\
 &\le C_T h^2B_h^6\le C_{R_0,T}h^2.
\end{align*}
Finally, let
\[
 D_n=S(-t_{n+1})R_{2,n},\qquad
 M_m=\sum_{n=0}^{m-1}D_n.
\]
Then \(D_n\) is \(\Ff_{n+1}\)-measurable and \(\E_nD_n=0\).
Lemma~\ref{lem:martingale-L2-maximal} gives
\[
 \E\max_{0\le m\le J}\norm{M_m}{L^2(\T^3)}^2
 \le4\sum_{n=0}^{J-1}\E\norm{R_{2,n}}{L^2(\T^3)}^2
 \le C_{R_0,T}h^2.
\]
Since
\(\sum_{n<m}S(t_m-t_{n+1})R_{2,n}=S(t_m)M_m\),
unitarity proves the assertion.
\end{proof}

\subsection{Nonlinear phase}\label{sec:R3-estimate}

We estimate the accumulated error from replacing the cubic Euler step
by the exact nonlinear phase. Set
\[
 \rho_h(z)=\mathcal N_h(z)-z+\ii hF(z),\qquad z\in\mathbb C.
\]

\begin{proposition}\label{prop:R3-estimate}
Let \(R_0\ge1\), \(T>0\), and let \(u_0\) be deterministic with
\(\norm{u_0}{H^1(\T^3)}\le R_0\). For integers \(N,J\ge1\) and
\(h>0\) with \(Jh\le T\),
\begin{equation}\label{eq:R3-sum-bound}
 \left(\E\left(\sum_{n=0}^{J-1}
          \norm{R_{3,n}}{L^2(\T^3)}\right)^2\right)^{1/2}
 \le C_{R_0,T}h,
\end{equation}
where the constant is independent of \(h,N,J\).
\end{proposition}

\begin{proof}
Recall that
\[
 R_{3,n}=S((1-\zeta_n)h)P_N
       [w_n-\ii hF(w_n)-\mathcal N_h(w_n)],\qquad
 w_n=S(\zeta_nh)u_N(t_n).
\]
Taylor's formula and the contraction of \(S(t)P_N\) give
\[
 |\rho_h(z)|\le\frac{h^2}{2}|z|^5,\qquad
 \norm{R_{3,n}}{L^2(\T^3)}
       \le\frac{h^2}{2}\norm{w_n}{L^{10}(\T^3)}^5.
\]
For \(v(t)=S(-t)u_N(t)\), the variation \(B_h\) in
Lemma~\ref{lem:broken-half-time} satisfies
\[
 B_h\le R_0+\int_0^{Jh}\norm{F(u_N(t))}{H^1(\T^3)}\dd t
       \le C_{R_0,T}
\]
by Lemma~\ref{lem:uniform-flows}. Hence Lemma~\ref{lem:frozen-L10}
implies
\begin{equation}\label{eq:phase-uniform-frozen-L10}
 \sum_{n=0}^{J-1}\int_{I_n}
       \norm{S(t)v(t_n)}{L^{10}(\T^3)}^{10}\dd t
 \le C_T B_h^{10}\le C_{R_0,T}.
\end{equation}
Since \(w_n=S(r_n)v(t_n)\), Cauchy--Schwarz and uniform sampling give
\begin{align*}
 \E\left(\sum_{n=0}^{J-1}\norm{R_{3,n}}{L^2(\T^3)}\right)^2
 &\le\frac{h^4J}{4}\sum_{n=0}^{J-1}
                          \E\norm{w_n}{L^{10}(\T^3)}^{10}\\
 &=\frac{h^3J}{4}\sum_{n=0}^{J-1}\int_{I_n}
                  \norm{S(t)v(t_n)}{L^{10}(\T^3)}^{10}\dd t\\
 &\le C_{R_0,T}h^2,
\end{align*}
where \(Jh\le T\) was used. Taking square roots proves the assertion.
\end{proof}

\section{Stability of the numerical map}\label{sec:stability}

For a fixed step \(n\), write
\begin{equation}\label{eq:single-step-map}
 \Phi_n(w)=S((1-\zeta_n)h)P_N
                    \mathcal N_h(S(\zeta_nh)w).
\end{equation}
Both inputs to \(\Phi_n\) use the same node \(\zeta_n\).

\subsection{Conditional stability near the Galerkin solution}
\label{sec:conditional-stability}

Throughout the rest of this section we assume the hypotheses of
Theorem~\ref{thm:global-unit-cutoff} with \(J\ge1\).
All implicit constants depend only on \(R_0,T\). Set
\begin{equation}\label{eq:combined-defect}
 e_n=U^n-u_N(t_n),\qquad
 d_n=\Phi_n(u_N(t_n))-u_N(t_{n+1})
       =-\sum_{j=1}^3R_{j,n}.
\end{equation}
Then \(e_n\) is \(\Ff_n\)-measurable and, by
\eqref{eq:deriv-full-defect},
\begin{equation}\label{eq:error-recursion}
 e_{n+1}=\Phi_n(u_N(t_n)+e_n)-\Phi_n(u_N(t_n))+d_n .
\end{equation}
Denote
\begin{equation}\label{eq:cell-weight}
 \begin{aligned}
 \lambda_n
 &=\int_0^h\bigl(1+\norm{S(s)u_N(t_n)}{L^\infty(\T^3)}^3
              +\norm{F(u_N(t_n+s))}{H^1(\T^3)}\bigr)\dd s\\
 &\quad+h^{-1}\norm{\E_n d_n}{L^2(\T^3)}
              +h^{-2}\E_n\norm{d_n}{L^2(\T^3)}^2 .
 \end{aligned}
\end{equation}
\textbf{Claim.} It holds that 
\begin{equation}\label{eq:defect-controls}
 \norm{d_n}{L^2(\T^3)}\lesssim h,\qquad
 \E_n\norm{d_n}{H^1(\T^3)}\lesssim\lambda_n, \qquad \sum_{n=0}^{J-1}\lambda_n\lesssim1 .
\end{equation}
{\it Proof of the claim.}
By Duhamel's formula and Lemma~\ref{lem:space-time-estimates},
\[
 \begin{aligned}
 S(s)u_N(t_n)
 &=u_N(t_n+s)+\ii\int_0^sS(s-r)P_NF(u_N(t_n+r))\dd r,\\
 \norm{S(s)u_N(t_n)}{L^3((0,h);L^\infty(\T^3))}
 &\le\norm{u_N}{L^3(I_n;L^\infty(\T^3))}
       +Ch^{1/18}\int_{I_n}\norm{F(u_N(t))}{H^1(\T^3)}\dd t .
 \end{aligned}
\]
Taking the \(\ell^3\) norm in \(n\), using \(h\le1\), and applying
Lemma~\ref{lem:uniform-flows} give
\begin{equation}\label{eq:frozen-cubic-sum}
 \begin{aligned}
 &\left(\sum_{n=0}^{J-1}\int_0^h
      \norm{S(s)u_N(t_n)}{L^\infty(\T^3)}^3\dd s\right)^{1/3}\\
 &\quad\le T^{1/18}\norm{u_N}{L^{18/5}(0,T;L^\infty(\T^3))}
           +C\int_0^{Jh}\norm{F(u_N(t))}{H^1(\T^3)}\dd t
 \lesssim1 .
 \end{aligned}
\end{equation}
The proof of Proposition~\ref{prop:R2-estimate} gives
\[
 \E_nR_{2,n}=0,\qquad
 \sum_{n=0}^{J-1}\E_n\norm{R_{2,n}}{L^2(\T^3)}^2\lesssim h^2 .
\]
For \(j=1,3\), Proposition~\ref{prop:R1-estimate} or
\ref{prop:R3-estimate}, respectively, yields
\[
 \sum_{n=0}^{J-1}\E\norm{R_{j,n}}{L^2(\T^3)}\lesssim h,\qquad
 \sum_{n=0}^{J-1}\E\norm{R_{j,n}}{L^2(\T^3)}^2
 \le\E\left(\sum_{n=0}^{J-1}\norm{R_{j,n}}{L^2(\T^3)}\right)^2
 \lesssim h^2 .
\]
Since each \(R_{j,n}\) is deterministic or depends only on \(\zeta_n\),
these estimates imply
\[
 \sum_{n=0}^{J-1}\norm{\E_n d_n}{L^2(\T^3)}\lesssim h,\qquad
 \sum_{n=0}^{J-1}\E_n\norm{d_n}{L^2(\T^3)}^2\lesssim h^2 .
\]
Together with \eqref{eq:frozen-cubic-sum}, this proves the last two
bounds in \eqref{eq:defect-controls}.

For the first two bounds, Duhamel's formula gives
\[
 \begin{aligned}
 d_n&=S((1-\zeta_n)h)P_N
       [\mathcal N_h(S(h\zeta_n)u_N(t_n))-S(h\zeta_n)u_N(t_n)]\\
 &\quad
       +\ii\int_0^h S(h-r)P_NF(u_N(t_n+r))\dd r .
 \end{aligned}
\]
For a smooth complex-valued function \(z\), we have
\[
 |\mathcal N_h(z)-z|\le h|z|^3,\qquad
 |\nabla(\mathcal N_h(z)-z)|\le3h|z|^2|\nabla z|.
\]
Combining these bounds with \(H^1(\T^3)\hookrightarrow L^6(\T^3)\)
and \eqref{eq:uniform-flow-energy} gives
\[
 \begin{aligned}
 \norm{d_n}{L^2(\T^3)}
 &\le h\norm{S(h\zeta_n)u_N(t_n)}{L^6(\T^3)}^3
          +\int_{I_n}\norm{u_N(t)}{L^6(\T^3)}^3\dd t\lesssim h,\\
 \E_n\norm{d_n}{H^1(\T^3)}
 &\lesssim\int_0^h\norm{S(r)u_N(t_n)}{L^\infty(\T^3)}^2\dd r
          +\int_{I_n}\norm{F(u_N(t))}{H^1(\T^3)}\dd t
 \lesssim\lambda_n .
 \end{aligned}
\]
This proves \eqref{eq:defect-controls}.

The next estimate controls the conditional sixth moment of the
error until it leaves a neighborhood of the Galerkin solution.

\begin{proposition}[Conditional stability]\label{prop:conditional-stability}
For \(0\le n<J\), on
\(\{\norm{e_n}{L^2(\T^3)}\le h^{5/6}\}\),
\begin{equation}\label{eq:conditional-moment}
 \E_n\bigl(h^2+\norm{e_{n+1}}{L^2(\T^3)}^2\bigr)^6
 \le(1+C\lambda_n)
       \bigl(h^2+\norm{e_n}{L^2(\T^3)}^2\bigr)^6 .
\end{equation}
The constant is independent of \(h,N,n\).
\end{proposition}

\begin{proof}
By \eqref{eq:error-recursion}, we have
\[
 e_{n+1}=Q_n(e_n)+d_n,\qquad
 Q_n(e_n)=\Phi_n(u_N(t_n)+e_n)-\Phi_n(u_N(t_n)).
\]
Taking the squared \(L^2(\T^3)\) norm gives
\[
 \norm{e_{n+1}}{L^2(\T^3)}^2
 =\norm{Q_n(e_n)}{L^2(\T^3)}^2
   +2\operatorname{Re}\langle Q_n(e_n),d_n\rangle_{L^2(\T^3)}
   +\norm{d_n}{L^2(\T^3)}^2 .
\]
We estimate the three terms in this order, on
\(\{\norm{e_n}{L^2(\T^3)}\le h^{5/6}\}\).

We first estimate the increase in the squared norm of \(Q_n(e_n)\).
For \(f\in\mathcal E_N\), Cauchy--Schwarz gives
\begin{equation}\label{eq:cutoff-inverse}
 \norm{f}{L^\infty(\T^3)}
 \lesssim N^{1/2}\norm{f}{H^1(\T^3)} .
\end{equation}
Consequently, \eqref{eq:uniform-flow-energy} and \(hN\le1\) imply
\begin{equation}\label{eq:scaled-inverse}
 \sqrt h\,\norm{S(h\zeta_n)u_N(t_n)}{L^\infty(\T^3)}
 \lesssim\sqrt{hN}\,\norm{u_N(t_n)}{H^1(\T^3)}\lesssim1 .
\end{equation}
For scalar \(z,w\in\mathbb C\) with \(\sqrt h\,|z|\lesssim1\), write
\[
 \mathcal N_h(z+w)-\mathcal N_h(z)
 =e^{-\ii h|z+w|^2}w+
     \bigl(e^{-\ii h|z+w|^2}-e^{-\ii h|z|^2}\bigr)z .
\]
Since
\[
 \bigl|e^{-\ii h|z+w|^2}-e^{-\ii h|z|^2}\bigr|
 \le\min\{2,h|w|^2\}+2h|z||w|\lesssim\sqrt h\,|w|,
\]
we have \(|\mathcal N_h(z+w)-\mathcal N_h(z)|\lesssim|w|\).
Retaining the phase multiplying \(w\), whose modulus is one, gives
\begin{equation}\label{eq:scalar-phase-increase}
 \begin{aligned}
 &\bigl||\mathcal N_h(z+w)-\mathcal N_h(z)|^2-|w|^2\bigr|\\
 &\quad\lesssim h\bigl(|z|^2|w|^2+|z||w|^3\bigr)\\
 &\quad\lesssim h\bigl((1+|z|^3)|w|^2+|w|^{7/2}\bigr),
 \end{aligned}
\end{equation}
where \(|z||w|^3\le\frac13|z|^3|w|^2+\frac23|w|^{7/2}\).
Apply these bounds with \(z=S(h\zeta_n)u_N(t_n)\) and
\(w=S(h\zeta_n)e_n\). Unitarity of \(S(t)\), the contraction of
\(P_N\), and \((\int f\,\dd\mu)_+\le\int(f)_+\,\dd\mu\) yield
\[
 \norm{Q_n(e_n)}{L^2(\T^3)}\lesssim\norm{e_n}{L^2(\T^3)}
\]
and
\[
 \begin{aligned}
 &\left(\norm{Q_n(e_n)}{L^2(\T^3)}^2
                 -\norm{e_n}{L^2(\T^3)}^2\right)_+\\
 &\quad\lesssim h\bigl(1+
        \norm{S(h\zeta_n)u_N(t_n)}{L^\infty(\T^3)}^3\bigr)
                                  \norm{e_n}{L^2(\T^3)}^2\\
 &\qquad\quad+h\norm{S(h\zeta_n)e_n}{L^{7/2}(\T^3)}^{7/2},
 \end{aligned}
\]
where \(r_+=\max\{r,0\}\).
Conditionally on \(\Ff_n\), \(e_n\) is fixed and \(h\zeta_n\) is
uniform on \([0,h]\). Thus
\[
 h\E_n\bigl(1+
       \norm{S(h\zeta_n)u_N(t_n)}{L^\infty(\T^3)}^3\bigr)
 =\int_0^h\bigl(1+\norm{S(s)u_N(t_n)}{L^\infty(\T^3)}^3\bigr)\dd s
 \le\lambda_n .
\]
Moreover, Lemma~\ref{lem:space-time-estimates} with \(p=7/2\) gives
\begin{equation}\label{eq:conditional-free-power}
 \begin{aligned}
 h\E_n\norm{S(h\zeta_n)e_n}{L^{7/2}(\T^3)}^{7/2}
 &=\int_0^h\norm{S(r)e_n}{L^{7/2}(\T^3)}^{7/2}\dd r\\
 &\lesssim N^{1/4}\norm{e_n}{L^2(\T^3)}^{7/2}.
 \end{aligned}
\end{equation}
On the event under consideration,
\begin{equation}\label{eq:radius-absorption}
 N^{1/4}\norm{e_n}{L^2(\T^3)}^{3/2}
 \le N^{1/4}h^{5/4}=h(hN)^{1/4}\le h\le\lambda_n .
\end{equation}
Taking conditional expectations in the squared-norm increment and
using \eqref{eq:conditional-free-power}--\eqref{eq:radius-absorption}
therefore proves
\begin{equation}\label{eq:squared-phase-increase}
 \E_n\left(\norm{Q_n(e_n)}{L^2(\T^3)}^2
                   -\norm{e_n}{L^2(\T^3)}^2\right)_+
 \lesssim\lambda_n\norm{e_n}{L^2(\T^3)}^2 .
\end{equation}

\smallskip
We next split the cross term into its linear part and the nonlinear
correction,
\[
 \langle Q_n(e_n),d_n\rangle_{L^2(\T^3)}
 =\langle S(h)e_n,d_n\rangle_{L^2(\T^3)}
    +\langle Q_n(e_n)-S(h)e_n,d_n\rangle_{L^2(\T^3)} .
\]
For the linear part, \(\Ff_n\)-measurability of \(e_n\),
definition \eqref{eq:cell-weight}, and
\(2h\norm{e_n}{L^2(\T^3)}
       \le h^2+\norm{e_n}{L^2(\T^3)}^2\) give
\begin{equation}\label{eq:linear-pairing-moments}
 \begin{aligned}
 |\E_n\langle S(h)e_n,d_n\rangle_{L^2(\T^3)}|
 &\le\norm{e_n}{L^2(\T^3)}\norm{\E_n d_n}{L^2(\T^3)}\\
 &\lesssim\lambda_n\bigl(h^2+\norm{e_n}{L^2(\T^3)}^2\bigr),\\
 \E_n|\langle S(h)e_n,d_n\rangle_{L^2(\T^3)}|^2
 &\le\norm{e_n}{L^2(\T^3)}^2\E_n\norm{d_n}{L^2(\T^3)}^2\\
 &\lesssim\lambda_n\bigl(h^2+\norm{e_n}{L^2(\T^3)}^2\bigr)^2 .
 \end{aligned}
\end{equation}
In the first bound, \(\E_nR_{2,n}=0\) eliminates the quadrature
defect from \(\E_n d_n\).

For the nonlinear correction, the scalar phase identity above and
\(|e^{-\ii h|z+w|^2}-1|\le\sqrt{2h}|z+w|\) imply
\begin{equation}\label{eq:scalar-phase-remainder}
 |\mathcal N_h(z+w)-\mathcal N_h(z)-w|
 \lesssim\sqrt h\,(|z||w|+|w|^2).
\end{equation}
By unitarity, \(P_Nd_n=d_n\), and \eqref{eq:cutoff-inverse}, we obtain
\begin{equation}\label{eq:defect-pairing}
 \begin{aligned}
 &|\langle Q_n(e_n)-S(h)e_n,d_n\rangle_{L^2(\T^3)}|\\
 &\quad\lesssim\sqrt h\,
      \norm{S(h\zeta_n)u_N(t_n)}{L^\infty(\T^3)}
      \norm{e_n}{L^2(\T^3)}\norm{d_n}{L^2(\T^3)}\\
 &\qquad\quad+\sqrt h\,\norm{e_n}{L^2(\T^3)}^2
              \norm{S((\zeta_n-1)h)d_n}{L^\infty(\T^3)}\\
 &\quad\lesssim
 \bigl(h\norm{S(h\zeta_n)u_N(t_n)}{L^\infty(\T^3)}^2
                   +\norm{d_n}{H^1(\T^3)}\bigr)
     \norm{e_n}{L^2(\T^3)}^2+\norm{d_n}{L^2(\T^3)}^2 .
 \end{aligned}
\end{equation}
The last step uses Young's inequality and \(hN\le1\). Taking
conditional expectations and applying \eqref{eq:defect-controls} yield
\[
 \E_n|\langle Q_n(e_n)-S(h)e_n,d_n\rangle_{L^2(\T^3)}|
 \lesssim\lambda_n\norm{e_n}{L^2(\T^3)}^2
                  +\E_n\norm{d_n}{L^2(\T^3)}^2 .
\]

\smallskip
The final term in the squared error satisfies, by
\eqref{eq:cell-weight} and \eqref{eq:defect-controls},
\[
 \E_n\norm{d_n}{L^2(\T^3)}^2\le h^2\lambda_n,\qquad
 \norm{d_n}{L^2(\T^3)}^2\lesssim h^2 .
\]
\smallskip
To estimate the sixth moment, retain the linear pairing and
collect the positive remainder into
\[
 Y_n=\left(\norm{e_{n+1}}{L^2(\T^3)}^2-\norm{e_n}{L^2(\T^3)}^2
       -2\operatorname{Re}\langle S(h)e_n,d_n\rangle_{L^2(\T^3)}
       \right)_+ .
\]
The squared-error expansion implies
\[
 \begin{aligned}
 Y_n&\le
 \left(\norm{Q_n(e_n)}{L^2(\T^3)}^2
                 -\norm{e_n}{L^2(\T^3)}^2\right)_+\\
 &\quad+2|\langle Q_n(e_n)-S(h)e_n,d_n\rangle_{L^2(\T^3)}|
       +\norm{d_n}{L^2(\T^3)}^2 .
 \end{aligned}
\]
Hence the estimates above give
\begin{equation}\label{eq:positive-remainder-mean}
 \E_nY_n\lesssim\lambda_n
             \bigl(h^2+\norm{e_n}{L^2(\T^3)}^2\bigr).
\end{equation}
The pathwise bounds
\(\norm{Q_n(e_n)}{L^2(\T^3)}\lesssim\norm{e_n}{L^2(\T^3)}\)
and \(\norm{d_n}{L^2(\T^3)}\lesssim h\) also imply
\[
 Y_n+|\langle S(h)e_n,d_n\rangle_{L^2(\T^3)}|
 \lesssim h^2+\norm{e_n}{L^2(\T^3)}^2 .
\]
Since
\[
 \norm{e_{n+1}}{L^2(\T^3)}^2
 \le\norm{e_n}{L^2(\T^3)}^2+
       2\operatorname{Re}\langle S(h)e_n,d_n\rangle_{L^2(\T^3)}+Y_n ,
\]
Taylor's formula gives
\[
 \begin{aligned}
 &\bigl(h^2+\norm{e_{n+1}}{L^2(\T^3)}^2\bigr)^6\\
 &\quad\le\bigl(h^2+\norm{e_n}{L^2(\T^3)}^2\bigr)^6
       +12\bigl(h^2+\norm{e_n}{L^2(\T^3)}^2\bigr)^5
            \operatorname{Re}\langle S(h)e_n,d_n\rangle_{L^2(\T^3)}\\
 &\qquad\quad+
       C\bigl(h^2+\norm{e_n}{L^2(\T^3)}^2\bigr)^4
            |\langle S(h)e_n,d_n\rangle_{L^2(\T^3)}|^2
       +C\bigl(h^2+\norm{e_n}{L^2(\T^3)}^2\bigr)^5Y_n .
 \end{aligned}
\]
For the final computation, write
\[
 H_n=h^2+\norm{e_n}{L^2(\T^3)}^2.
\]
Since \(e_n\) is \(\Ff_n\)-measurable, \(H_n\) and its powers can
be taken outside \(\E_n\). Then
\[
 \begin{aligned}
\E_n H_{n+1}^6 &\le H_n^6+
      12H_n^5\operatorname{Re}
         \E_n\langle S(h)e_n,d_n\rangle_{L^2(\T^3)}\\
 &\qquad+CH_n^4
         \E_n|\langle S(h)e_n,d_n\rangle_{L^2(\T^3)}|^2
      +CH_n^5\E_nY_n\\
 &\le H_n^6+
      12H_n^5\bigl|
         \E_n\langle S(h)e_n,d_n\rangle_{L^2(\T^3)}\bigr|\\
 &\qquad+CH_n^4
         \E_n|\langle S(h)e_n,d_n\rangle_{L^2(\T^3)}|^2
      +CH_n^5\E_nY_n .
 \end{aligned}
\]
Substituting \eqref{eq:linear-pairing-moments} and
\eqref{eq:positive-remainder-mean} into the three terms yields
\[
 \begin{aligned}
 \E_n H_{n+1}^6
 &\le H_n^6+C\lambda_nH_n^5H_n
            +C\lambda_nH_n^4H_n^2+C\lambda_nH_n^5H_n\\
 &\le(1+C\lambda_n)H_n^6 .
 \end{aligned}
\]
Replacing \(H_n\) by its definition proves
\eqref{eq:conditional-moment}.
\end{proof}

\begin{remark}
The argument above also proves \eqref{eq:conditional-moment} with
the sixth power replaced by any fixed integer \(p\ge2\), with
constants depending on \(p\). The choice \(p=6\) is made for the
subsequent stopping-time argument. 
\end{remark}

\subsection{Maximal temporal error}\label{sec:propagation}

We apply the conditional moment estimate up to the first crossing of
each error level, then use the mass bound to control larger errors.

\begin{proposition}\label{prop:temporal-error}
Under the assumptions of Theorem~\ref{thm:global-unit-cutoff},
\begin{equation}\label{eq:temporal-error}
 \E\max_{0\le n\le J}\norm{U^n-u_N(t_n)}{L^2(\T^3)}^2
 \le C_{R_0,T}h^2 .
\end{equation}
\end{proposition}

\begin{proof}
Since \(e_0=0\), the case \(J=0\) is immediate. For \(J\ge1\),
orthogonal projection and \(|\mathcal N_h(z)|=|z|\) give
\begin{equation}\label{eq:iteration-mass}
 \norm{U^{n+1}}{L^2(\T^3)}
 \le\norm{\mathcal N_h(S(\zeta_nh)U^n)}{L^2(\T^3)}
 =\norm{U^n}{L^2(\T^3)}\le\norm{u_0}{L^2(\T^3)} .
\end{equation}
Together with mass conservation for \(u_N\), this gives
\(\norm{e_n}{L^2(\T^3)}^2\le4R_0^2\), so all moments are finite.

For \(0<r\le h^{5/3}\), set
\[
 \tau_r=\min\bigl(
    \{0\le n\le J:\norm{e_n}{L^2(\T^3)}^2\ge r\}\cup\{J+1\}\bigr).
\]
On \(\{\tau_r>n\}\in\Ff_n\) we have
\(\norm{e_n}{L^2(\T^3)}<h^{5/6}\). Thus
\eqref{eq:conditional-moment} yields
\[
 \begin{aligned}
 &\E_n\bigl(h^2+\norm{e_{(n+1)\wedge\tau_r}}{L^2(\T^3)}^2\bigr)^6\\
 &\quad=
   \ind_{\{\tau_r\le n\}}
        \bigl(h^2+\norm{e_{n\wedge\tau_r}}{L^2(\T^3)}^2\bigr)^6
   +\ind_{\{\tau_r>n\}}
        \E_n\bigl(h^2+\norm{e_{n+1}}{L^2(\T^3)}^2\bigr)^6\\
 &\quad\le(1+C\lambda_n)
        \bigl(h^2+\norm{e_{n\wedge\tau_r}}{L^2(\T^3)}^2\bigr)^6 .
 \end{aligned}
\]
Iterating this inequality and using \(e_0=0\) gives
\[
 \begin{aligned}
 \E\bigl(h^2+\norm{e_{J\wedge\tau_r}}{L^2(\T^3)}^2\bigr)^6
 \le h^{12}\prod_{n=0}^{J-1}(1+C\lambda_n)
 \le C_{R_0,T}h^{12}.
 \end{aligned}
\]
Consequently, by the definition of the stopping time \(\tau_r\) and Markov's
inequality, we obtain
\begin{equation}\label{eq:crossing-probability}
 \begin{aligned}
 \Prob\left(\max_{0\le n\le J}\norm{e_n}{L^2(\T^3)}^2\ge r\right)
 &=\Prob\left(\norm{e_{J\wedge\tau_r}}{L^2(\T^3)}^2\ge r\right)\\
 &\le\frac{\E\bigl(h^2+
                  \norm{e_{J\wedge\tau_r}}{L^2(\T^3)}^2\bigr)^6}
                 {(h^2+r)^6}
 \lesssim\frac{h^{12}}{(h^2+r)^6}.
 \end{aligned}
\end{equation}
Using tail integral formula,  the mass bound and \eqref{eq:crossing-probability}, we have that 
\[
 \begin{aligned}
 \E\max_{0\le n\le J}\norm{e_n}{L^2(\T^3)}^2
 &=\int_0^{4R_0^2}\Prob(\max_{0\le n\le J}\norm{e_n}{L^2(\T^3)}^2\ge r)\dd r\\
  &=\int_0^{h^{5/3}}\Prob(\max_{0\le n\le J}\norm{e_n}{L^2(\T^3)}^2\ge r)\dd r
      +\int_{h^{5/3}}^{4R_0^2}\Prob(\max_{0\le n\le J}\norm{e_n}{L^2(\T^3)}^2\ge r)\dd r\\
 &\le C\int_0^{h^{5/3}}\frac{h^{12}}{(h^2+r)^6}\dd r+4R_0^2\Prob\left(
           \max_{0\le n\le J}\norm{e_n}{L^2(\T^3)}^2\ge h^{5/3}\right)\\
 &\le Ch^2\int_0^\infty(1+s)^{-6}\dd s+C_{R_0,T}h^2
 \le C_{R_0,T}h^2 .
 \end{aligned}
\]
This proves \eqref{eq:temporal-error}.
\end{proof}

\section{Proof of Theorem~\ref{thm:global-unit-cutoff}}\label{sec:main-proof}

\begin{proof}
The mass estimate \eqref{eq:rawmass} follows from
\eqref{eq:iteration-mass}. By \eqref{eq:total-error-decomposition},
Minkowski's inequality and Propositions~\ref{prop:Galerkin-spatial}
and~\ref{prop:temporal-error},
\begin{align*}
 &\left(\E\max_{0\le n\le J}
          \norm{U^n-u(t_n)}{L^2(\T^3)}^2\right)^{1/2}\\
 &\quad\le
 \left(\E\max_{0\le n\le J}
          \norm{U^n-u_N(t_n)}{L^2(\T^3)}^2\right)^{1/2}
       +\sup_{0\le t\le T}\norm{u_N(t)-u(t)}{L^2(\T^3)}\\
 &\quad\le C_{R_0,T}(h+N^{-1}),
\end{align*}
which proves \eqref{eq:global-error}. Finally, the Fourier support of
\(e_n=U^n-u_N(t_n)\) lies in \(E_N\), so
\[
 \norm{e_n}{H^1(\T^3)}^2
 =\sum_{k\in E_N}(1+|k|^2)|\widehat e_n(k)|^2
 \le(1+3N^2)\norm{e_n}{L^2(\T^3)}^2 .
\]
Thus \eqref{eq:uniform-flow-energy}, \eqref{eq:temporal-error} and
\(hN\le1\) yield
\begin{align*}
 \E\max_{0\le n\le J}\norm{U^n}{H^1(\T^3)}^2
 &\le2\sup_{0\le t\le T}\norm{u_N(t)}{H^1(\T^3)}^2
     +2(1+3N^2)\E\max_{0\le n\le J}\norm{e_n}{L^2(\T^3)}^2\\
 &\le C_{R_0,T}\bigl(1+(hN)^2\bigr)\le C_{R_0,T}.
\end{align*}
This proves \eqref{eq:global-H1-moment}.
\end{proof}

\begin{remark}[Fourier pseudospectral implementation]\label{rem:IN}
Let \(I_N\) denote trigonometric interpolation in \(\mathcal E_N\)
at \(2\pi j/L\), \(j\in E_N\), \(L=2N+1\).
Theorem~\ref{thm:global-unit-cutoff} also holds for
\[
 U^0=P_Nu_0,\qquad
 U^{n+1}=S((1-\zeta_n)h)I_N\mathcal N_h(S(\zeta_nh)U^n).
\]
In fact, discrete Parseval gives exact mass conservation.

Use the comparison equation
\(\ii\partial_t v+\Delta v=I_NF(v)\), \(v(0)=P_Nu_0\).
It conserves mass and
\(\tfrac12\norm{\nabla v}{L^2}^2+\tfrac14\norm{v}{\ell_N^4}^4\),
where grid norms use weight \(L^{-3}\).
For \(f\in\mathcal E_{3N}\), each \(k\in E_N\) receives at most
\(27\) coefficients \(\widehat f(k+L\ell)\), all with
\(|k+L\ell|\ge |k|\). Thus, writing \(A_N=I_N-P_N\),
\[
 \norm{I_Nf}{H^s}\lesssim\norm{f}{H^s}\quad(s=0,1),\qquad
 \norm{A_Nf}{L^2}\lesssim\norm{(I-P_N)f}{L^2}
 \le N^{-1}\norm{f}{H^1}.
\]
Hence Lemma~\ref{lem:uniform-flows} applies by the same energy and
Duhamel estimates, and the additional term \(A_NF(v)\) in the
spatial error has \(L^1(0,T;L^2)\) norm \(O(N^{-1})\).

For Lemma~\ref{lem:half-time-cubic} with inputs in \(\mathcal E_N\),
only \(S(-t)A_N B_{\boldsymbol M}\) needs attention.
Ordering the input scales as \(M_1\ge M_2\ge M_3\), aliasing requires
\(N<6M_1\) and \(M_1\le2\sqrt3 N\). The folded output frequency
has length at most \(|k_1-k_2+k_3|\), so the time frequency after
applying \(S(-t)\) is still \(O(M_1^2)\). By Plancherel and
\eqref{eq:half-time-dyadic-product},
\[
 \norm{S(-t)A_N B_{\boldsymbol M}}{H^{1/2}(\T_P;L^2)}
 \lesssim M_1\norm{B_{\boldsymbol M}}{L^2((0,P)\times\T^3)}
 \lesssim (M_3/M_2)^{1/2}\prod_{j=1}^3 b_j(M_j).
\]
The same dyadic summation applies since only boundedly many \(M_1\)
occur. This gives \eqref{eq:broken-half-time} for the interpolated
cubic and hence the same quadrature variance.

For the phase and stability estimates, use discrete Parseval and
the sampling inequality \(\norm{w}{\ell_N^p}\lesssim_p\norm{w}{L^p}\)
for \(w\in\mathcal E_N\), \(1\le p<\infty\), obtained by cell
averaging and Bernstein's inequality in each coordinate.
For \eqref{eq:defect-controls}, apply
\[
 |(\mathcal N_h-I)(a)-(\mathcal N_h-I)(b)|
 \lesssim h(|a|^2+|b|^2)|a-b|
\]
at adjacent nodes. On \(\mathcal E_N\) the grid difference symbols
\((L/\pi)|\sin(\pi k_i/L)|\) are comparable to \(|k_i|\).
Thus \(\norm{I_N(\mathcal N_h(w)-w)}{H^1}
\lesssim h\norm{w}{L^\infty}^2\norm{w}{H^1}\).
The conditional moment and stopping arguments now carry over.
\end{remark}

\section{Numerical experiments}\label{sec:numerical-experiments}
\begingroup
\setlength{\abovedisplayskip}{5pt}
\setlength{\belowdisplayskip}{5pt}
\setlength{\intextsep}{13pt}
We use the Fourier pseudospectral scheme in Remark~\ref{rem:IN} with
cutoff \(N\) and \(2N+1\) grid points in each direction. In both examples
we take \(h=T/N\), so \(hN=T\le1\).
We compare the proposed randomized splitting method with Lie and
Strang splitting.

For each initial datum, we compute a single reference solution
\(u^{\mathrm{ref}}\) by filtered Lie splitting with a sufficiently large
Fourier cutoff \(N^{\mathrm{ref}}\) and a step size satisfying
\(h^{\mathrm{ref}}(N^{\mathrm{ref}})^2\le 1/4\).
To approximate the projection \(P_{N^{\mathrm{ref}}}\), we evaluate
the nonlinear flow on a finer grid before truncating its Fourier series.

Let \(U_m^n\) denote the numerical solution on path \(m\) at \(t_n=nh\).
We estimate the left-hand side of~\eqref{eq:global-error} by replacing
\(u(t_n)\) with \(u^{\mathrm{ref}}(t_n)\) and averaging over \(M\) paths. The
\(L^2\) error reported in Figures~\ref{fig:num-fourier}
and~\ref{fig:cubic-convergence} is
\[
 \left(\frac1M\sum_{m=1}^M\max_{0\le n\le N}
 \norm{U_m^n-u^{\mathrm{ref}}(t_n)}{L^2(\T^3)}^2\right)^{1/2}.
\]
The norm uses the normalized measure \(\dd\mu\) and includes all
reference modes. We take \(M=32\) independent paths for the proposed
method and \(M=1\) for Lie and Strang splitting.

All three methods use full three-dimensional complex FFTs for the
timing experiments. We measure the CPU time per path on the same
core of an Intel Xeon Gold 5215 processor. We report the mean over
three rounds, rotating the order of the methods each round.
The timings cover only the \(N\) time steps and include random
sampling for the proposed method.

\begingroup
\setlength{\abovedisplayskip}{8pt}
\setlength{\belowdisplayskip}{8pt}
\setlength{\abovedisplayshortskip}{5pt}
\setlength{\belowdisplayshortskip}{7pt}
\medskip
\noindent\textbf{Example 1.} We fix the initial datum
\[
 u_0(x)=\frac12\biggl(1+\sum_{j\ge0}a_j
 \frac{e^{\ii q_j\cdot x}}{|q_j|}\biggr),\qquad a_j=\frac{16}{16+j}.
\]
The wave vectors are set as
\[
 q_0=(3,3,2),\quad q_1=(6,2,2),\quad
 q_{j+2}=2(q_{j,3},q_{j,1},q_{j,2}).
\]
Here \(q_{j,r}\) denotes the \(r\)-th component of \(q_j\).
The recursion gives \(|q_j|^2=22\cdot2^j\).
The cyclic permutation ensures that the wave vectors span
\(\mathbb R^3\) while preserving the resonance condition.
Since \(22\cdot2^j\le 1+|q_j|^2\le 23\cdot2^j\), the norm
in~\eqref{eq:fourier-Sobolev} satisfies, for \(\eta\ge0\),
\[
 \norm{u_0}{H^{1+\eta}}^2
 =\frac14+\frac14\sum_{j\ge0}a_j^2
 \frac{(1+|q_j|^2)^{1+\eta}}{|q_j|^2}
 \sim_{\eta} \sum_{j\ge0}\frac{2^{j\eta}}{(16+j)^2}.
\]
For \(\eta=0\) the series converges, whereas for every \(\eta>0\)
its terms grow without bound.
Thus \(u_0\in H^1(\T^3)\) but \(u_0\notin H^{1+\eta}(\T^3)\) for any
\(\eta>0\).

\begin{figure}[!htbp]
 \centering
 \includegraphics[width=\linewidth]{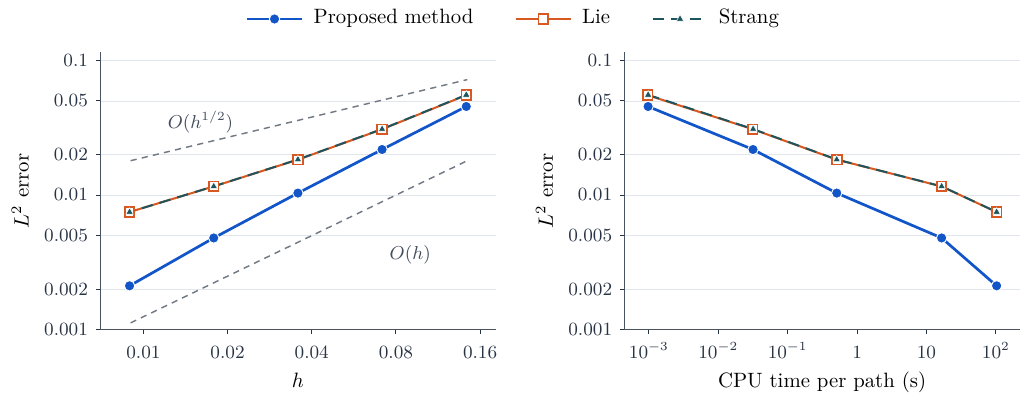}
 \caption{Example 1. \(L^2\) error versus step size \(h\) (left) and mean CPU time
 per path with full three-dimensional FFTs (right) for \(h=7\pi/(22N)\) and \(N=7,14,28,56,112\).
 Grey dashed lines indicate orders \(1/2\) and \(1\).}
 \label{fig:num-fourier}
\end{figure}
\endgroup

\begingroup
\setlength{\abovedisplayskip}{5pt}
\setlength{\belowdisplayskip}{5pt}
\setlength{\intextsep}{13pt}
\medskip
\phantomsection\label{ex:num-cubic}

We take \(T=7\pi/22\) and \(N=7,14,28,56,112\), with \(h=7\pi/(22N)\).
\endgroup
We use \(N^{\mathrm{ref}}=192\) for the reference solution.
Figure~\ref{fig:num-fourier} shows that the proposed method gives the
smallest error on all five grids at comparable cost per path. Its error
follows the first-order reference line, while the Lie and Strang errors
nearly coincide and decrease more slowly. At \(N=112\), all three methods
take about \(102.5\) CPU seconds per path. The error of the proposed method is
\(2.12\times10^{-3}\), compared with \(7.48\times10^{-3}\) for Lie and
\(7.49\times10^{-3}\) for Strang. Even at \(N=56\), the proposed method
achieves a smaller error (\(4.81\times10^{-3}\)) than either deterministic
method at \(N=112\), using only \(16.5\) CPU seconds per path.

\noindent\textbf{Example 2.} We fix the initial datum
\[
 u_0(x)=A\bigl(1+0.01B(x)\bigr)e^{\ii\varphi(x)/2},\qquad
 B(x)=
 \begin{cases}
 C\exp\!\bigl(-1/(1-4|x|^2/\pi^2)\bigr), & |x|<\pi/2,\\
 0, & |x|\ge\pi/2,
 \end{cases}
\]
on \([-\pi,\pi)^3\), with \(A,C>0\) chosen so that
\(\norm{u_0}{L^2}=\norm{B}{L^2}=1\).
The initial density \(|u_0|^2=A^2(1+0.01B)^2\) is smooth and radial.
For this example we take
\[
 q_0=(4,0,0),\qquad q_1=(4,4,0),\qquad q_{j+2}=2q_j.
\]
With \(a_j=16/(16+j)\) as in Example~1, we define
\[
 \varphi(x)=\sum_{j\ge0}\frac{a_j}{3|q_j|}
 \sum_{r=1}^3\cos(q_{j,1}x_r)\cos(q_{j,2}x_{r+1}).
\]
Here we adopt the convention \(x_4=x_1\).

Since \(|q_j|^2=16\cdot2^j\), orthogonality gives, for \(\eta\ge0\),
\[
 \norm{\varphi}{H^{1+\eta}}^2
 \sim_{\eta}\sum_{j\ge0}\frac{2^{j\eta}}{(16+j)^2}.
\]
As in Example~1, the series converges only for \(\eta=0\).
Thus \(\varphi\in H^1(\T^3)\), and the chain rule gives \(u_0\in H^1(\T^3)\).
Since \(|u_0|\ge A>0\) and \(\|\varphi\|_\infty<1\), any higher Sobolev
regularity of \(u_0\) would carry over to \(\varphi=2\operatorname{Arg}(u_0)\)
by smooth composition. Hence \(u_0\notin H^{1+\eta}(\T^3)\) for any \(\eta>0\).

We take \(T=\pi/4\) and \(N=4,8,16,32,64\), with \(h=\pi/(4N)\).
We project the full initial datum, \(U^0=P_Nu_0\), without renormalization
and use \(N^{\mathrm{ref}}=128\) for the reference solution.

Figure~\ref{fig:cubic-evolution} shows how the initial radial bump
develops into an array of bright spots. The central peak at \(3T/32\)
becomes a local minimum at \(7T/16\). At \(T\), sharp peaks reappear
with fine oscillations between them.

\begin{figure}[!htbp]
 \centering
 \includegraphics[width=\linewidth]{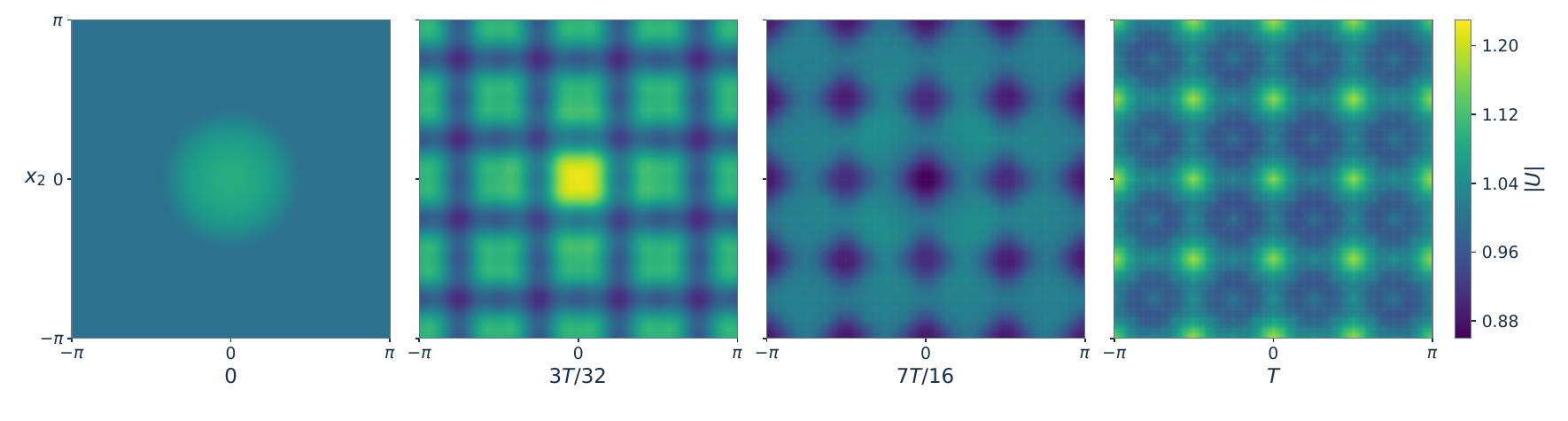}
 \caption{Example 2. Modulus \(|U|\) of the first randomized path on
 \(x_3=\pi/16\) with \(N=64\). From left to right, \(t=0,\ 3T/32,\ 7T/16\)
 and \(T=\pi/4\). All panels use the same colour scale.}
 \label{fig:cubic-evolution}
\end{figure}
\endgroup

\begingroup
\setlength{\intextsep}{13pt}
Figure~\ref{fig:cubic-density} compares the density perturbations on the
plane \(x_3=\pi/16\) at \(t=T\). The randomized path in Figure~\ref{fig:cubic-evolution}
resolves both the peaks and the fine oscillations of the reference solution.
Lie splitting smooths out these oscillations, whereas Strang splitting
produces a more pronounced checkerboard pattern.
Of the three methods, the proposed method gives the closest visual
match to the reference solution on this slice.

\begin{figure}[!htbp]
 \centering
 \includegraphics[width=\linewidth]{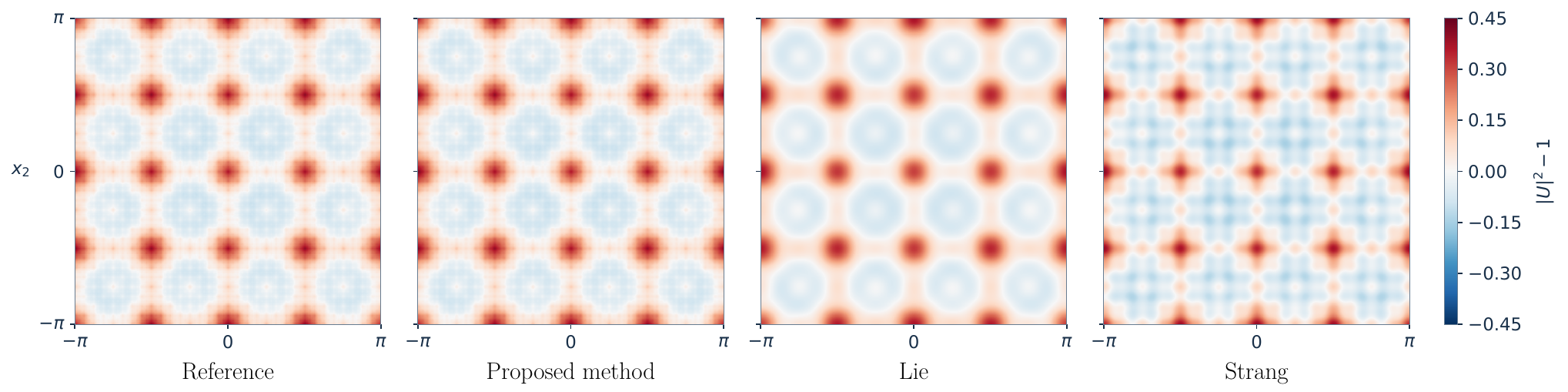}
 \caption{Example 2. Density perturbation \(|U|^2-1\) on \(x_3=\pi/16\)
 at \(T=\pi/4\). From left to right, we show the filtered Lie reference
 (\(N^{\mathrm{ref}}=128\)), the first path of the proposed method, Lie splitting
 and Strang splitting (\(N=64\)) on a common colour scale.}
 \label{fig:cubic-density}
\end{figure}

Figure~\ref{fig:cubic-convergence} shows the error in the complex solution
over the full domain and time interval. The error of the proposed method
nearly halves with each refinement, consistent with first-order convergence. On every grid, all 32 randomized paths have
smaller maximum \(L^2\) errors than either deterministic method.
On each grid, the 95\% bootstrap interval for the proposed method's error
lies within \(5.3\%\) of the estimate (\(20\,000\) resamples of the 32 paths).

The Lie and Strang errors decrease more slowly. For both methods, the
overall slope is closer to one half than to one, although these five grids
do not establish an asymptotic rate.

\begin{figure}[!htbp]
 \centering
 \includegraphics[width=\linewidth]{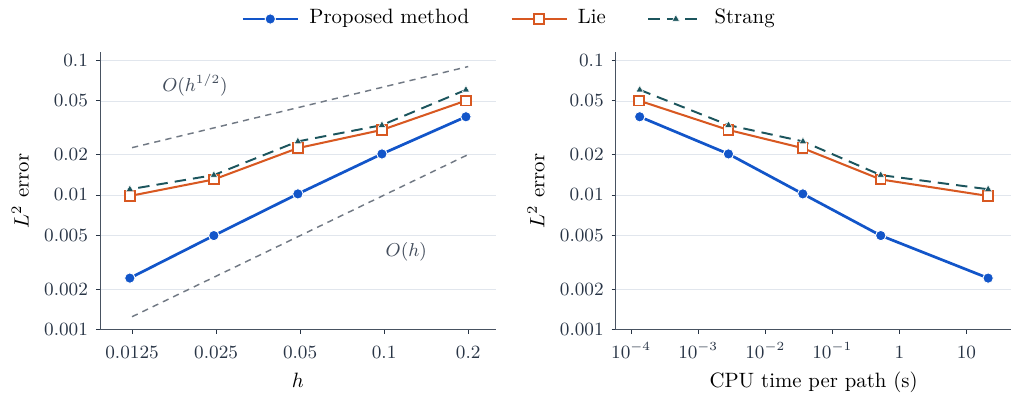}
 \caption{Example 2. \(L^2\) error versus step size \(h\) (left) and mean CPU time
 per path (right). Grey dashed lines indicate orders \(1/2\) and \(1\).}
 \label{fig:cubic-convergence}
\end{figure}

As the right panel of Figure~\ref{fig:cubic-convergence} shows, the proposed
method on the second-finest grid achieves about half the error of either
Lie or Strang splitting on the finest grid. It uses only about \(1/40\)
of the CPU time per path (\(0.53\) versus \(21.1\) seconds).
On the finest grid, all three methods have nearly identical costs per
path, yet the proposed method reduces the error by a factor of more than
four compared with either deterministic method.
\endgroup

In both examples, the proposed method exhibits first-order convergence
in \(L^2\) at the resonant step sizes tested here, in agreement with
\eqref{eq:global-error} for \(H^1\) initial data and \(h=T/N\).
At comparable CPU cost per path, its accuracy advantage over Lie and Strang
splitting grows with each refinement. In Example~2, the proposed method
also resolves the fine oscillations between the density peaks at \(t=T\).

\section{Conclusion}\label{sec:conclusion}

We have established first-order strong convergence of a projected
randomized splitting method for the defocusing cubic nonlinear
Schr\"odinger equation on \(\mathbb T^3\) at energy regularity.
For deterministic initial data in \(H^1(\mathbb T^3)\), the maximal
root-mean-square \(L^2(\mathbb T^3)\) error is bounded by
\(C_{R,T}(h+N^{-1})\) under \(hN\le1\), where
\(\|u_0\|_{H^1(\mathbb T^3)}\le R\).
Choosing \(N=\lfloor h^{-1}\rfloor\) therefore gives first-order
convergence on every fixed finite time interval.
The method uses one random sample per step.
The proof combines martingale cancellation for the randomized
quadrature errors with a nonlinear stability analysis based on
periodic Strichartz estimates and a stopping-time argument.
Both numerical experiments confirm the predicted first-order
convergence.

\section*{Acknowledgements}
B. Li is supported by the National Natural Science Foundation of China (Grant No. 12401308) and the Natural Science Foundation of Sichuan Province (Grant No. 2026NSFSC0749)
Y. Wu is supported by NSFC 12494544.


\end{document}